\documentclass[11pt,reqno]{amsart}
\usepackage{amsmath,amssymb,amsthm,mathtools,mathrsfs}
\usepackage[T1]{fontenc}
\usepackage{lmodern}
\usepackage{microtype}
\usepackage{enumitem}
\usepackage[colorlinks,linkcolor=blue,citecolor=blue,urlcolor=blue]{hyperref}

\theoremstyle{plain}
\newtheorem{theorem}{Theorem}[section]
\newtheorem{proposition}[theorem]{Proposition}
\newtheorem{lemma}[theorem]{Lemma}
\newtheorem{corollary}[theorem]{Corollary}
\theoremstyle{definition}
\newtheorem{definition}[theorem]{Definition}
\newtheorem{example}[theorem]{Example}
\theoremstyle{remark}
\newtheorem{remark}[theorem]{Remark}
\numberwithin{equation}{section}

\newcommand{\Q}{\mathbb{Q}}
\newcommand{\R}{\mathbb{R}}
\newcommand{\C}{\mathbb{C}}
\newcommand{\Z}{\mathbb{Z}}
\newcommand{\A}{\mathbb{A}}
\newcommand{\cO}{\mathcal{O}}
\newcommand{\Nm}{\mathrm{N}_{F/\Q}}

\newcommand{\SO}{\mathrm{SO}}
\newcommand{\Or}{\mathrm{O}}
\newcommand{\GL}{\mathrm{GL}}

\newcommand{\Spin}{\mathrm{Spin}}
\newcommand{\Std}{\mathrm{Std}}
\newcommand{\Sym}{\mathrm{Sym}}

\newcommand{\Hx}{H_x}
\newcommand{\quot}[1]{[#1]}            
\newcommand{\cpl}{D}                    

\newcommand{\sphdual}[1]{X_{#1}}        
\newcommand{\Hecke}{\mathcal{H}}
\newcommand{\Hstd}{\mathcal{H}^{\mathrm{std}}}  
\newcommand{\Per}{\mathcal{P}}
\newcommand{\expo}{\vartheta}           
\newcommand{\Sob}{\mathcal{S}}
\newcommand{\vol}{\mathrm{vol}}
\newcommand{\supp}{\mathrm{supp}}
\newcommand{\pr}{\mathrm{pr}}
\DeclareMathOperator{\disc}{disc}
\newcommand{\SL}{\mathrm{SL}}

\hypersetup{pdfauthor={Jun Wen},
  pdftitle={Nonvanishing of central L-values for definite SO(n+1) x SO(n) via equidistribution of stabilizer orbits}}

\begin{document}
\ifdefined\pdftexversion
  {\fontencoding{OT1}\fontsize{9}{11}\selectfont}
\fi

\title[Central nonvanishing for definite orthogonal groups]
{Nonvanishing of central $L$-values for definite $\SO(n+1)\times\SO(n)$
via equidistribution of stabilizer orbits}

\author{Jun Wen}


\begin{abstract}
Let $V$ be a totally definite quadratic space of dimension $d\geq5$
over a totally real field $F$, with maximal Witt index at every
finite place. Fix a nonzero smooth form $f$ in an irreducible
automorphic representation $\Pi$ of $\SO(V)$ with generic global
Arthur parameter. For every admissible rational line $Fx$ of
sufficiently large complexity $D$, we obtain $\gg D^\eta$ distinct
global standard transfers for some $\eta>0$. They arise from
automorphic representations $\sigma$ of $\SO(x^\perp)$ with generic
Arthur parameters, nonzero periods against $f$ and
$L(\tfrac12,\Pi\times\sigma)\ne0$. The bound holds even if we
prescribe nonempty open sets of tempered standard Satake parameters
at finitely many good places. If we also require pairwise separation
at every such place, we obtain $\gg(\log D)^{s_*}$ transfers, where
$s_*$ is the least split rank of $\SO(x^\perp)$ at these places.

Effective equidistribution due to Einsiedler, Lindenstrauss,
Mohammadi and Wieser yields a period-weighted spectral limit.
Its local factors are equivalent to pushed-forward spherical
Plancherel measure, with densities given by local Ichino--Ikeda
integrals. Using Jiang and Zhang's theorem, we show that summands with generic
Arthur parameter, tempered components at the selected places and
nonzero central value carry asymptotically all the period weight.
Independently of that theorem, we prove the Witt-index-zero case of
their Generic Summand Conjecture under the same hypotheses.
\end{abstract}

\maketitle

\section{Introduction}\label{sec:intro}

Michel and Venkatesh \cite{MV07} use the equidistribution of Heegner
points to study central Rankin--Selberg values. They show that the
number of class group characters giving nonzero central values grows
at least as a positive power of the discriminant. The simplest
form of their argument gives a single nonzero value: Duke's theorem \cite{Duke88} controls the mean square of a fixed
form on a growing packet of Heegner points. Parseval's identity
on the class group then gives a nonzero toric period, and
Waldspurger's formula \cite{Wal85} gives a nonzero central value.

We prove an analogous power bound for adjacent special orthogonal
groups. Fix a form $f$ on $\SO(V)$ and vary the rational line $Fx$.
On each stabilizer $\SO(x^\perp)$ we count distinct standard transfers
of representations with a nonzero period against $f$ and a nonzero
central value. For every sufficiently complex admissible line, the
count is $\gg D^\eta$ for some $\eta>0$, where $D$ is the complexity
of the line. This holds even when we prescribe arbitrarily small
open sets of tempered parameters at finitely many good places.
For pairwise separation at all these places simultaneously, we
obtain a lower bound by a positive power of $\log D$.

\subsection{The main result}\label{ss:main}

Let $F$ be a totally real number field with ring of integers $\cO$
and adele ring $\A$. Let $(V,Q)$ be a quadratic space of dimension
$d\geq5$ over $F$. We impose two hypotheses.
\begin{enumerate}[label=\textup{(H\arabic*)},leftmargin=*]
\item\label{H1} The form $Q$ is positive definite at every real place.
\item\label{H2} At every finite place $v$, the Witt index of
$V_v=V\otimes_F F_v$ is $\lfloor d/2\rfloor$.
\end{enumerate}
Over $\Q$ these hypotheses are compatible precisely when
$d\equiv0,\pm1\pmod8$. The sums of seven, eight and nine squares
give the first examples. In particular, definite $\SO(5)$ over $\Q$
is excluded. Five squares over $\Q(\sqrt5)$ give an example in
dimension five. See Proposition~\ref{prop:existence} and
Example~\ref{ex:squares}. For level-one computations in dimensions
seven, eight and nine, see Chenevier and Renard \cite{CR15}.

Put $G=\SO(V)$ and, for $0\ne x\in V(F)$, let
$\Hx=\SO(x^\perp)$ be the subgroup fixing $x$.
It depends only on the line $Fx$. This gives the pair
$\SO(n+1)\supset\SO(n)$ with $n=d-1$.
For $J=G$ or $\Hx$, give the compact quotient
$\quot{J}=J(F)\backslash J(\A)$ its invariant probability measure.
We work with irreducible automorphic realizations in $L^2(\quot{J})$,
which are cuspidal by anisotropy.

Both groups are compact at the real places and quasi-split at the
finite places (Lemma~\ref{lem:complement}). We use the classification
of Arthur and Ta\"ibi \cite{Art13,Taibi19}. A global Arthur parameter
is \emph{generic} if its Arthur $\SL_2$ is trivial.
For representations with generic parameters we write $\Std$ for
the standard isobaric transfer to a general linear group, as in
\S\ref{ss:arthur}.

Fix an irreducible realization $\Pi\subset L^2(\quot{G})$ with
generic global Arthur parameter and a nonzero smooth vector
$f\in\Pi$. For $\sigma\subset L^2(\quot{\Hx})$ and a smooth
$\varphi\in\sigma$, the adjacent Gross--Prasad period
\cite{GP92,GGP12} is
\begin{equation}\label{eq:period}
  \Per_x(f,\varphi)=
    \int_{\quot{\Hx}} f(h)\overline{\varphi(h)}\,dh.
\end{equation}
When $\sigma$ has generic parameter, we write
$L(s,\Pi\times\sigma)=L(s,\Std(\Pi)\times\Std(\sigma))$.
We use completed $L$-functions. For generic global parameters the
archimedean parameters are tempered (see \S\ref{ss:JZ}), so the
archimedean factors are holomorphic and nonzero at $s=\tfrac12$.
Thus the central nonvanishing statements also hold for the finite
$L$-functions.

\subsubsection*{Local conditions}
Fix an $\cO$-lattice $L\subset V$. Write $L_v=L\otimes_{\cO}\cO_v$.
A finite place $v$ is \emph{good} if it has odd residue characteristic,
$L_v$ is unimodular and $f$ is right invariant under $K_v=\SO(L_v)$.
At a finite set $R$ of good places we prescribe unit square classes
$\varepsilon_v\in\cO_v^\times/\cO_v^{\times2}$.
A rational line $Fx\subset V$ is called
\emph{$(R,\varepsilon)$-admissible} if, for every $v\in R$,
there exists $y_v\in F_vx\cap L_v$ such that
$Q(y_v)\in\varepsilon_v$. When the local data are fixed,
we simply say that $Fx$ is \emph{admissible}.
The complexity $\cpl(Fx)$ is the least absolute field norm of a
nonzero value of $Q$ on $Fx\cap L$. See
Definition~\ref{def:admissible}. By Lemma~\ref{lem:lines}, there are
infinitely many admissible lines, only finitely many of which lie
below any given complexity bound.

For $v\in R$ choose $x_v\in L_v$ with $Q(x_v)\in\varepsilon_v$.
Write $H_v$ for its stabilizer in $G(F_v)$ and put
$K_{H,v}=H_v\cap K_v$. All model lines $F_vx_v$ for this class lie
in one $K_v$-orbit. For an admissible line $Fx$, transport to this
model gives a well-defined
standard Satake parameter $B_{\sigma,v}$ whenever $\sigma_v$ is
spherical for $K_{x,v}=\Hx(F_v)\cap K_v$.
Write $\sphdual{v}$ for the compact space of standard parameters
of unitary $K_{H,v}$-spherical representations of $H_v$.
When $H_v$ is even orthogonal, the standard parameter identifies
outer-conjugate representations.

Let $\sphdual{v}^{\mathrm{temp}}$ be the locus where all
eigenvalues have absolute value one. A standard parameter has
\emph{simple spectrum} if its eigenvalues are pairwise distinct.

\begin{theorem}\label{thm:main}
Let $F$, $V$, $\Pi$, $f$ and $L$ be as above.
Fix a nonempty finite set $R$ of good places
and unit classes $\varepsilon=(\varepsilon_v)_{v\in R}$.
For each $v\in R$ let $\Omega_v$ be a nonempty relatively
open subset of $\sphdual{v}^{\mathrm{temp}}$.

For every integer $M\geq1$ there is a threshold
$D_M$, depending on $M$ and the fixed data, such that
every $(R,\varepsilon)$-admissible line $Fx$ with
$\cpl(Fx)\geq D_M$ admits at least $M$ irreducible automorphic
realizations $\sigma_j\subset L^2(\quot{\Hx})$
and smooth vectors $\varphi_j\in\sigma_j$
satisfying the following conditions for $1\leq j\leq M$.
\begin{enumerate}[label=\textup{(\roman*)}]
\item\label{main:generic}
The global Arthur parameter of $\sigma_j$ is generic.
\item\label{main:local}
For each $v\in R$, the component $\sigma_{j,v}$ is
tempered and $K_{x,v}$-spherical, where $K_{x,v}=\Hx(F_v)\cap K_v$.
Its transported standard Satake parameter $B_{\sigma_j,v}$
belongs to $\Omega_v$ and has simple spectrum.
\item\label{main:period}
$\Per_x(f,\varphi_j)\ne0$.
\item\label{main:L}
$L(\tfrac12,\Pi\times\sigma_j)\ne0$.
\end{enumerate}
For each $v\in R$, the $M$ parameters $B_{\sigma_j,v}$ are
pairwise distinct.
In particular, the $\sigma_j$ are pairwise non-isomorphic,
as are their standard transfers.
\end{theorem}

One may take $\Omega_v=\sphdual{v}^{\mathrm{temp}}$ for all $v\in R$.
The same $f$ works for all $M$ and all the lines in the theorem.
\subsubsection*{Quantitative refinements}
Write $D=\cpl(Fx)$, $s_v=\operatorname{rank}_{F_v}H_v$ and
$s_*=\min_{v\in R}s_v$. We give two lower bounds on each
admissible line of sufficiently large complexity.

Let $N_x$ count the distinct global standard transfers of
representations satisfying \ref{main:generic}--\ref{main:L},
each counted once regardless of its period weight.
Theorem~\ref{thm:power-growth} gives
\[
  N_x\gg\frac{D^{\,2\delta/(2d-1)}}{\log D},
\]
where $\delta$ is the exponent in Theorem~\ref{thm:equi}.
We distinguish the transfers at auxiliary places outside $R$.
Their parameters at $v\in R$ lie in $\Omega_v$ and may coincide.

If we require pairwise separation at every $v\in R$ simultaneously,
Corollary~\ref{cor:fixed-places} gives a family of size
$\gg(\log D)^{s_*}$. In Theorem~\ref{thm:main} we may take
$D_M=\exp(CM^{1/s_*})$ and require
\[
  d_v(B_{\sigma_i,v},B_{\sigma_j,v})\geq cM^{-1/s_v}
  \qquad(i\ne j,\ v\in R),
\]
where $d_v$ is the metric of \S\ref{ss:fixed-places} and
$c,C>0$ depend only on the fixed data.

\subsubsection*{The Generic Summand Conjecture}
Since $V$ has Witt index zero, the Bessel module at the datum $x$
is the space of restrictions to $\quot{\Hx}$ of smooth forms in
$\Pi$. In this setting Jiang and Zhang's Generic Summand Conjecture
\cite[Conjecture~2.3]{JZ20} asks for a generic summand at some
datum. The case $M=1$ already gives this conclusion.

\begin{corollary}\label{cor:gsc}
Let $F$, $V$ and $\Pi$ be as above and fix a nonzero
smooth vector $f\in\Pi$. For every integer $M\geq1$
there are infinitely many rational lines $Fx$ for
which the index-zero Bessel module of $\Pi$ has
nonzero projection onto at least $M$ irreducible
automorphic realizations $\sigma_j$ of $\Hx$ with
generic global Arthur parameters and pairwise
non-isomorphic standard transfers.
For each $j$ there is a smooth $\varphi_j\in\sigma_j$
such that
\[
  \Per_x(f,\varphi_j)\ne0,\qquad
  L(\tfrac12,\Pi\times\sigma_j)\ne0.
\]
In particular, the Witt-index-zero case of the Generic Summand
Conjecture holds for $\Pi$ under hypotheses \ref{H1} and \ref{H2}.
\end{corollary}

The Generic Summand Conjecture itself follows from
Theorem~\ref{thm:selection} and the identification of the
index-zero Bessel period in \S\ref{ss:bessel}, independently
of Jiang and Zhang's central nonvanishing theorem.

\subsection{The spectral argument}\label{ss:method}

Let $\Xi_v$ be the spherical matrix coefficient of $\Pi_v$
normalized by $\Xi_v(1)=1$. The positive-definite function $\Xi_v|_{H_v}$
determines a probability measure on the full unitary spherical
dual of $H_v$.
We write $\mu_v=\mu_{\Pi_v,\varepsilon_v}$ for its push-forward to
$\sphdual{v}$ under the standard Satake map
(\S\ref{ss:local-statement}).

Write $r_x f$ for the restriction of $f$ to $\quot{\Hx}$ and
$w_x(\sigma)$ for the squared norm of its projection onto the
full $\sigma$-isotypic subspace. Let $\mathcal A_x(R)$ be the set
of isomorphism classes in the automorphic spectrum of $\Hx$
spherical at $R$ with respect to the $K_{x,v}$. Put
$B_\sigma=(B_{\sigma,v})_{v\in R}$ for these classes and
$\mu_R=\bigotimes_{v\in R}\mu_v$.
For a fixed spherical Hecke function $h$ on the product of
the model groups, invariant under the orthogonal outer actions,
Theorem~\ref{thm:spectral} gives
\begin{equation}\label{eq:intro-limit}
  \frac{\displaystyle\sum_{\sigma\in\mathcal A_x(R)}
           w_x(\sigma)\widehat h(B_\sigma)}
       {\lVert r_x f\rVert^2}
  =\int \widehat h\,d\mu_R
    +O_{f,h}\bigl(\cpl(Fx)^{-\delta}\bigr)
\end{equation}
for some $\delta>0$ and all admissible lines of sufficiently large
complexity. The denominator tends to $\lVert f\rVert^2$.
Approximating continuous functions by spherical Hecke transforms
gives the weak convergence of the normalized period-weighted
measures
\[
  \frac{1}{\lVert r_x f\rVert^2}
  \sum_{\sigma\in\mathcal A_x(R)}
    w_x(\sigma)\,\delta_{B_\sigma}
  \Longrightarrow
  \bigotimes_{v\in R}\mu_v
  \qquad(\cpl(Fx)\to\infty).
\]

The key is to use the same test function on $\quot{G}$ for every
admissible line. Put $H_R=\prod_{v\in R}H_v$ and
$K_R=\prod_{v\in R}K_v$, viewed inside $G(\A)$ by taking identity
components outside $R$. For each $Fx$ choose $k_x\in K_R$
conjugating the local stabilizers to the fixed models $H_v$.
Using the right $K_R$-invariance of $f$, Lemma~\ref{lem:transport}
writes the numerator of \eqref{eq:intro-limit} as
\[
  \int_{\quot{\Hx}}\Phi_h(gk_x^{-1})\,dg,
  \qquad
  \Phi_h(g)=\int_{H_R}h(y)f(gy)\overline{f(g)}\,dy.
\]
Thus all dependence on $Fx$ lies in the translated orbit
$\quot{\Hx}k_x^{-1}$. The translating elements lie in a fixed
compact group, so Theorem~\ref{thm:equi} applies uniformly.

Einsiedler, Lindenstrauss, Mohammadi and Wieser
\cite[Corollary~2.3]{ELMW25} prove equidistribution for the image
of a spin orbit. In Section~\ref{sec:equi} we extend their estimate
to translates and average over spinor components to obtain the
estimate for the full special orthogonal orbit.
The ambient integral of $\Phi_h$
is $\lVert f\rVert^2\int\widehat h\,d\mu_R$
(Lemma~\ref{lem:ambient}), which gives the main term in
\eqref{eq:intro-limit} after normalization.

For each $v\in R$, genericity of $\Pi$ and the bound of Luo,
Rudnick and Sarnak \cite{LRS99} give
\[
  \expo(\Pi_v)=\max_{\alpha\in S(\Pi_v)}
  \bigl|\log_{q_v}|\alpha|\bigr|<\tfrac12.
\]
The resulting decay makes $\Xi_v|_{H_v}$ square-integrable,
so spherical Plancherel gives a density for the restriction
measure. More precisely, Proposition~\ref{prop:full-support} gives
\[
  \mu_v=(s_{H_v})_*\bigl(I_{\Pi_v}\,\nu_{H_v}\bigr),
  \qquad
  I_{\Pi_v}(\sigma_v)=
    \int_{H_v}\Xi_v(y)\overline{\omega_{\sigma_v}(y)}\,dy,
\]
where $\nu_{H_v}$ is spherical Plancherel measure, $s_{H_v}$
is the standard Satake map and $\omega_{\sigma_v}$ is the
normalized spherical function of a tempered spherical
representation $\sigma_v$ of $H_v$. We normalize Haar measure
on $H_v$ by $\vol(K_{H,v})=1$.
The strict exponent bound makes the pullback of $I_{\Pi_v}$
to the compact parameter torus real analytic. Since the torus
is connected and the density has integral one, its zero set
on the torus has Haar measure zero. Thus the restriction measure
is equivalent to spherical Plancherel measure, and $\mu_v$ has
full tempered support.

The density $I_{\Pi_v}$ is the unnormalized local Gross--Prasad
integral. The unramified calculation of Ichino and Ikeda
\cite{II10}, extended by analytic continuation in
Remark~\ref{rem:euler}, gives
\[
  I_{\Pi_v}(\sigma_v)=\Delta_{G,v}\,
  \frac{L(\tfrac12,\Pi_v\times\sigma_v)}
       {L(1,\Pi_v,\mathrm{Ad})L(1,\sigma_v,\mathrm{Ad})}.
\]
Here $\Delta_{G,v}$ is the factor $\Delta_G$ of
Remark~\ref{rem:euler} at $v$. The proof of full support does
not require this explicit evaluation.

To obtain tempered components from a weak limit, we use a
property of the unitary dual. An eigenvalue off the unit circle
occurs together with its conjugate inverse. Thus a sequence of
non-tempered parameters can have a tempered limit only if some
eigenvalues coalesce. The tempered parameters with simple spectrum
therefore form an open subset of $\sphdual{v}$
(Lemma~\ref{lem:open-temp}). This subset has full $\mu_v$-measure.
Consequently, the summands whose parameters lie in these open sets
at every $v\in R$ account for asymptotically all the period weight
(Corollary~\ref{cor:full-weight}).
At each fixed $v\in R$, the largest proportion of the period
weight carried by a single standard parameter tends to zero
(Remark~\ref{rem:nonconcentration}). Corollary~\ref{cor:fixed-places}
bounds this proportion by $O((\log D)^{-s_v})$. The same bound
holds for the proportion in any ball of radius $\rho/\log D$
in the tempered locus, for some fixed $\rho>0$. These estimates
concern period weights and give no unweighted counting asymptotic.

Inside each $\Omega_v$ we choose $M$ disjoint nonempty open sets
$U_{v,1},\ldots,U_{v,M}$ of tempered parameters with simple
spectrum. Each has positive measure. Applying
Proposition~\ref{prop:selection} to the $M$ products
$\prod_{v\in R}U_{v,j}$ gives $M$ summands with nonzero periods
against the same $f$, distinguished at every $v\in R$.
Temperedness at even one such place forces genericity, since
a nontrivial Arthur segment gives exponent at least $1/2$.

Jiang and Zhang \cite[Theorem~5.7]{JZ20} then give central
nonvanishing for each selected summand. The same argument
applies to every class contributing to the numerator of
\eqref{eq:full-weight}. Consequently, summands with generic
global Arthur parameter and nonzero central value account
for asymptotically all the period weight.

\subsubsection*{From period weights to a count of transfers}
The period weights can be uneven, so we seek a lower bound for
$N_x$ that does not require estimates for individual periods.
In \S\ref{ss:power-growth} we attach to each summand a column
$p_\sigma$ of Hecke eigenvalues at $m$ auxiliary places outside
$R$ and form the Hermitian matrix
\[
   B_x=\sum_\sigma w_x(\sigma)b(B_\sigma)\,p_\sigma p_\sigma^*.
\]
We choose a Hecke transform $b$ with positive $\mu_R$-mean
that is nonpositive outside the prescribed open sets of tempered
parameters with simple spectrum. Let $W$ be the span of the
columns with $w_x(\sigma)b(B_\sigma)>0$. These columns come from
summands satisfying \ref{main:generic}--\ref{main:L}, and
isomorphic standard transfers give identical columns. Thus
$\dim W\leq N_x$. Since $B_x$ is nonpositive on $W^\perp$,
its number of positive eigenvalues, counted with multiplicity,
is at most $\dim W$ and hence gives a lower bound for $N_x$.

The unramified Ichino--Ikeda evaluation of the local density
(Remark~\ref{rem:euler}) gives a uniform positive lower bound for
the variances of the auxiliary Hecke eigenvalues. Since the limit
is a product measure, the main term of $B_x$ is $\gamma>0$ times
the diagonal matrix of these variances plus the positive semidefinite
outer product of the vector of means with itself. It is therefore uniformly positive definite. Even as $m$ grows, each matrix entry involves
only two auxiliary operators. Effective equidistribution therefore
allows us to control the Hilbert--Schmidt norm of the error and
show that all but $o(m)$ eigenvalues are positive. Choosing the auxiliary places
with $X<q_v\leq 2X$ for $X=D^{2\delta/(2d-1)}$ gives $m\asymp X/\log X$ and hence the
power bound of Theorem~\ref{thm:power-growth}.

\subsection{Related work and organization}\label{ss:related}

A related rank argument appears in the conditional proof of
Michel and Venkatesh \cite[\S4.1]{MV07}. They detect linear
independence of translates on the class group by a determinant.
Here the Hecke test imposing the local conditions can change sign,
so we count positive eigenvalues of the matrix of Hecke integrals.
Their unconditional power bound combines the first moment with
subconvexity. Our count uses no bound for individual central
values or periods.

For $\mathrm U(2,1)\times\mathrm U(1,1)$, Michel, Ramakrishnan
and Yang \cite{MRY23} use a relative trace formula to compute
the second moment of Bessel periods as the representation on
the larger group varies in a holomorphic family. They deduce
quantitative nonvanishing of central Rankin--Selberg values. The setting of Constantinescu and Nordentoft
\cite{CN25} also features a fixed form and varying cycles.
For a fixed Hecke--Maass cusp form on the modular surface they
prove nonvanishing for a density-one set of closed geodesics
ordered by length.

Venkatesh \cite{Ven10} discusses the use of equidistribution to
study mean values of $L$-functions in higher rank. The geometry of
our stabilizer orbits goes back to the work of Ellenberg and
Venkatesh \cite{EV08} on representations of quadratic forms.
The effective adelic period theorem of Einsiedler, Margulis,
Mohammadi and Venkatesh \cite{EMMV20} precedes the estimate
of \cite{ELMW25} used here.

Nelson and Venkatesh \cite[\S25.7(4) and Theorem~31.11]{NV21}
average branching coefficients for a fixed pair of groups as the
parameters on the smaller group vary at an archimedean place
where the ambient group is quasi-split.
Here $G$ is compact at every real place. We fix $f$ and the
local conditions, vary the rational line, and distinguish the
transfers on each stabilizer at every prescribed place.
For other averages involving
central values and periods, see Feigon and Whitehouse \cite{FW09},
Tsuzuki \cite{Tsu19}, and Kuga and Tsuzuki \cite{KT24}.
Mao and Wan \cite{MW26} propose a relative trace formula comparison
for orthogonal Gan--Gross--Prasad periods and prove the fundamental
lemma for the unit element.

We rely on three preprints for equidistribution and classification.
We use the effective equidistribution theorem of \cite{ELMW25}
and the endoscopic classification of \cite{Art13,Taibi19} with
the local intertwining results of \cite{AGIKMS} and the
stabilization input explained in \cite[\S1.14]{HD26}.
For central nonvanishing we apply \cite[Theorem~5.7]{JZ20}.
Jiang and Zhang defer the full unramified computation for non-split
groups to joint work with Soudry. Zhang \cite{Zha22} states the
formula and outlines its proof.

Section~\ref{sec:prelim} treats the quadratic spaces and the
fixed-place parameter criterion. Section~\ref{sec:equi} deduces the
translated orbit estimate from \cite[Corollary~2.3]{ELMW25}.
Section~\ref{sec:local} proves the local restriction theorem.
Section~\ref{sec:selection} establishes the spectral limit and selects
a generic summand. Remark~\ref{rem:nonsplit} specifies the hypotheses
needed for each step. Section~\ref{sec:central} proves the main
theorem and its Bessel-module consequence. In \S\ref{ss:JZ}
we discuss the classification and the unramified computation
used in Jiang and Zhang's proof. In \S\ref{ss:distinct} we vary
the line to construct
an infinite family of standard transfers with pairwise
non-isomorphic local components at every place in $R$.
In \S\ref{ss:power-growth} we use Hecke operators at auxiliary
places to count distinct transfers on a single line.
In \S\ref{ss:fixed-places} we bound the period weight of small
balls in the tempered parameter space to obtain quantitative
separation at the prescribed places.

\subsection{Notation}\label{ss:notation}

Places of $F$ are denoted by $v$. For a finite place, $\cO_v$ is the
ring of integers of $F_v$ and $q_v$ is the cardinality of its residue
field. We write $\A=F_\infty\times\A_f$. The bilinear form of $Q$ is
$\langle x,y\rangle=Q(x+y)-Q(x)-Q(y)$, and a lattice is
\emph{unimodular} if it is self-dual for this form. We write
$d=2r+1$ or $d=2r$, so that $r=\lfloor d/2\rfloor$. Inner products are
linear in the first variable. Inner products and norms of functions on a compact adelic quotient refer to the
invariant probability measure. The notation $A\ll B$ means
$\lvert A\rvert\leq CB$ with a constant $C$ depending only on the
data declared fixed.

\section{Quadratic spaces, Arthur parameters and admissible lines}\label{sec:prelim}

We determine when \ref{H1} and \ref{H2} hold, describe the local
stabilizers and give a criterion for genericity at a single good place.
We conclude by constructing admissible lines of arbitrarily large
complexity.

\subsection{Existence of the quadratic spaces}\label{ss:existence}

For a place $v$ of $F$ let $(a,b)_v\in\{\pm1\}$ be the Hilbert symbol. For a
nondegenerate quadratic space $W\cong\langle a_1,\dots,a_m\rangle$ over $F_v$
we write $\det W=a_1\cdots a_m\in F_v^\times/F_v^{\times2}$ and use the Hasse
invariant $c_v(W)=\prod_{i<j}(a_i,a_j)_v$. Including the diagonal terms
as in O'Meara's convention multiplies $c_v(W)$ by
$\prod_i(a_i,a_i)_v=(\det W,-1)_v$. For global $W$ this factor
has product one by reciprocity. Let $\mathbb{H}=\langle1,-1\rangle$
be the hyperbolic plane. Recall that $d=2r+1$ or $d=2r$.

\begin{proposition}\label{prop:existence}
Let $F$ be a totally real number field and let $d\geq 3$.
A quadratic space $V$ of dimension $d$ satisfying
\ref{H1} and \ref{H2} exists if and only if
\[
\begin{cases}
  [F:\Q]\dfrac{r(r+1)}{2}\equiv 0\pmod{2},
      & d=2r+1,\\[6pt]
  r\equiv 0\pmod{2},\quad
  [F:\Q]\dfrac{r}{2}\equiv 0\pmod{2},
      & d=2r.
\end{cases}
\]
In even dimension, such a quadratic space has trivial
determinant class and is unique up to isometry.
In odd dimension, every totally positive determinant class
occurs and determines the quadratic space up to isometry.
Consequently, in odd dimension $V$ is unique up to isometry
and totally positive scaling.

In particular, the special orthogonal group $G=\SO(V)$
is unique up to $F$-isomorphism in either parity.
\end{proposition}

\begin{proof}
Put $d_F=[F:\Q]$ and fix a totally positive determinant class
$\delta\in F^\times/F^{\times2}$. By the local--global existence
theorem \cite[Theorem~72:1]{OMeara}, local spaces of dimension $d$
and determinant class $\delta$ come from a global space precisely
when $c_v=1$ almost everywhere and $\prod_v c_v=1$.
Uniqueness follows from Hasse--Minkowski. The positive definite
real spaces prescribed by \ref{H1} have $c_v=1$. Hilbert
reciprocity gives
\[
  \prod_{v<\infty}(-1,-1)_v=(-1)^{d_F},\qquad
  \prod_{v<\infty}(-1,\delta)_v=1.
\]

\emph{Odd dimension.}
For $d=2r+1$, condition \ref{H2} and the determinant prescribe
$V_v\simeq\mathbb H^r\perp\langle(-1)^r\delta\rangle$
at every finite place. Thus
\begin{align*}
  c_v(V_v)
  &=(-1,-1)_v^{r(r-1)/2}(-1,(-1)^r\delta)_v^r\\
  &=(-1,-1)_v^{r(r+1)/2}(-1,\delta)_v^r.
\end{align*}
These symbols are trivial almost everywhere, and
$\prod_v c_v(V_v)=(-1)^{d_F r(r+1)/2}$, independently of $\delta$.
This proves the odd-dimensional criterion for every totally
positive determinant class. Scaling $Q$ by a representative of
$\delta$ preserves both hypotheses and gives determinant class
$\delta^{d+1}=1$, proving uniqueness up to totally positive scaling.

\emph{Even dimension.}
For $d=2r$, condition \ref{H2} prescribes $V_v\simeq\mathbb H^r$
at every finite place, so
\[
  \det V_v=(-1)^r,\qquad
  c_v(V_v)=(-1,-1)_v^{r(r-1)/2}.
\]
The class $(-1)^r\delta$ is therefore a square at every finite
place, hence globally, since a nontrivial quadratic extension
has inert finite places. Total positivity forces $r$ even and
$\delta=1$. Conversely, for even $r$ and $\delta=1$ the local
determinants agree and the Hasse invariants are trivial almost
everywhere. Their product is
$(-1)^{d_F r(r-1)/2}=(-1)^{d_F r/2}$, giving the stated criterion
and uniqueness.

In either parity the group is unique up to $F$-isomorphism,
since scaling $Q$ leaves $\SO(V)$ unchanged.
\end{proof}

\begin{example}\label{ex:squares}
Over $\Q$, Proposition~\ref{prop:existence} gives precisely
$d\equiv0,\pm1\pmod8$ for $d\geq3$. In these dimensions the
finite-place models in its proof with $\delta=1$ have determinant
class and Hasse invariant both equal to $1$. By local classification
they agree with the sum of squares $I_d=\langle1,\dots,1\rangle$.
The first examples with $d\geq5$ are $I_7,I_8,I_9$.

Over a totally real field of even degree every odd $d\geq3$ is
admissible. For example, $I_5$ works over $\Q(\sqrt5)$.
The quaternion algebra $(-1,-1)$ over $\Q$ ramifies only at $2$
and $\infty$. Since $2$ is inert, the local degree there is two,
so the algebra splits at every finite place of $\Q(\sqrt5)$.
Thus the finite-place Hasse invariants in the odd-dimensional
formula with $r=2$ and $\delta=1$ agree with those of $I_5$.
\end{example}

\subsection{The stabilizers}\label{ss:complement}

\begin{lemma}\label{lem:complement}
Let $V$ satisfy \ref{H1} and \ref{H2}, and let
$x\in V(F)$ be nonzero. Put $W=x^\perp$.
Then $W$ is totally positive definite, and
$\Hx=\SO(W)$ is compact at every real place and
quasi-split at every finite place.

More precisely, at every finite place $v$:
\begin{enumerate}[label=\textup{(\alph*)}]
\item If $d=2r$, then $W_v$ has Witt index $r-1$,
and $\Hx$ is split over $F_v$.
\item If $d=2r+1$, then $W_v$ has Witt index $r$
or $r-1$. The group $\Hx$ is split if and only if
the signed discriminant
\[
  \delta(W)=(-1)^r\frac{\det V}{Q(x)}
\]
is trivial in $F_v^\times/F_v^{\times2}$.
Otherwise, $\Hx$ is the quasi-split non-split form
associated with $F_v(\sqrt{\delta(W)})$.
\end{enumerate}
\end{lemma}

\begin{proof}
By \ref{H1}, the vector $x$ is nonisotropic,
so $V=Fx\perp W$ and $W$ is nondegenerate and
totally positive definite.

Let $v$ be a finite place. By \ref{H2}, there is
a totally isotropic subspace $U\subset V_v$
of dimension $r$. Since $W_v$ is the kernel of
the linear form
\[
  u\longmapsto\langle x,u\rangle,
\]
the intersection $U\cap W_v$ is totally isotropic
and has dimension at least $r-1$. Consequently,
\[
  \operatorname{ind}(W_v)\geq r-1,
\]
where $\operatorname{ind}$ denotes the Witt index.

If $d=2r$, then $\dim W=2r-1$, whose maximal
possible Witt index is $r-1$. Equality therefore
holds, and $\Hx$ is split.

If $d=2r+1$, then $\dim W=2r$, and the Witt index
is either $r$ or $r-1$. In the first case, $W_v$
is hyperbolic and $\Hx$ is split. In the second
case, the anisotropic kernel of $W_v$ is binary,
so $\Hx$ is quasi-split but non-split.

The signed discriminant of a hyperbolic space of
dimension $2r$ is trivial, whereas that of a
space with anisotropic binary kernel is nontrivial.
Finally, the orthogonal decomposition $V=Fx\perp W$
gives
\[
  \det W=\frac{\det V}{Q(x)}
  \quad\bmod F^{\times2}.
\]
This proves the stated discriminant criterion.
\end{proof}

The argument applies also at dyadic places and imposes
no further condition on $Q(x)$. Thus both members of
every pair $(G,\Hx)$ are compact at the real places
and quasi-split at all finite places.

\subsection{Good places}\label{ss:good}

We first record some facts about unimodular lattices in odd residue
characteristic. A vector $x$ of a quadratic lattice over a local ring of
integers $\mathfrak o$ is called a \emph{unit vector} if
$Q(x)\in\mathfrak o^\times$.

\begin{lemma}\label{lem:goodplace}
Let $k$ be a nonarchimedean local field of odd residue
characteristic, with ring of integers $\mathfrak o$, and let
$L$ be a unimodular quadratic $\mathfrak o$-lattice of rank
at least two. Put $V=L\otimes_{\mathfrak o}k$,
$G=\SO(V)$, and $K=\SO(L)$.
\begin{enumerate}[label=\textup{(\alph*)}]
\item\label{gp:a}
For every $u\in\mathfrak o^\times$ there exists $x\in L$
such that $Q(x)=u$.

\item\label{gp:b}
If $x\in L$ is a unit vector, then
\[
  L=\mathfrak ox\perp M_x,\qquad M_x=x^\perp\cap L,
\]
where $M_x$ is unimodular. Moreover, the stabilizer $H_x$
of $x$ in $G$ is $\SO(M_x\otimes_{\mathfrak o}k)$, and
\[
  H_x(k)\cap K=\SO(M_x)
\]
is a hyperspecial subgroup of $H_x(k)$.

\item\label{gp:c}
If $x,x'\in L$ are unit vectors such that
$Q(x')\in Q(x)\mathfrak o^{\times2}$, then there exist
$g\in K$ and $a\in\mathfrak o^\times$ such that $gx=ax'$.
In particular, $g$ conjugates the stabilizers of $x$ and
$x'$, as well as their hyperspecial subgroups.
\end{enumerate}
\end{lemma}

\begin{proof}
\ref{gp:a}
The reduction of $L$ modulo the maximal ideal is a
nondegenerate quadratic space of dimension at least two
over the residue field. Every nondegenerate binary
quadratic space over a finite field of odd characteristic
represents every nonzero element: in the split case this
follows from the hyperbolic model, and in the anisotropic
case from surjectivity of the norm map of the quadratic
extension. Consequently, the reduction of $L$ represents
the image of every $u\in\mathfrak o^\times$.
Since a vector of nonzero norm is a nonsingular point
of the corresponding affine quadric, Hensel's lemma
lifts this representation to $L$.

\ref{gp:b}
Since
\[
  \langle x,x\rangle=2Q(x)\in\mathfrak o^\times,
\]
the orthogonal projection
\[
  y\longmapsto
  \frac{\langle y,x\rangle}{\langle x,x\rangle}x
\]
preserves $L$. This gives the asserted orthogonal
decomposition. Unimodularity of $L$ and of $\mathfrak ox$
implies unimodularity of $M_x$.

Restriction to $x^\perp$ identifies the stabilizer of $x$
with $\SO(M_x\otimes_{\mathfrak o}k)$, and restriction to
$M_x$ identifies its intersection with $K$ with $\SO(M_x)$.
Because $2$ is invertible and $M_x$ is unimodular, its
special orthogonal group scheme is reductive over
$\mathfrak o$. Its group of integral points is therefore
hyperspecial.

\ref{gp:c}
After multiplying $x'$ by a suitable unit, we may assume
$Q(x)=Q(x')$. For any unit vector $z\in L$, the reflection
\[
  \tau_z(y)=y-\frac{\langle y,z\rangle}{Q(z)}z
\]
preserves $L$. Since
\[
  Q(x-x')+Q(x+x')=4Q(x)\in\mathfrak o^\times,
\]
at least one of $x-x'$ and $x+x'$ has unit norm.

In the first case $\tau_{x-x'}(x)=x'$, and in the second
case $\tau_{x'}\tau_{x+x'}(x)=x'$.
Thus there exists $g_0\in\Or(L)$ sending $x$ to $x'$.

If $\det g_0=-1$, choose a unit vector $z\in M_{x'}$.
Such a vector exists by \ref{gp:a} when $M_{x'}$ has
rank at least two, and by unimodularity when its rank
is one. Then $\tau_zg_0$ has determinant one and still
sends $x$ to $x'$.
Undoing the initial scaling proves the assertion.
\end{proof}

Now fix an $\cO$-lattice $L\subset V$, and let $v$ be a finite place of
odd residue characteristic at which $L_v$ is unimodular. Then
$K_v=\SO(L_v)$ is a hyperspecial maximal compact subgroup of
$G_v=G(F_v)$. By Lemma~\ref{lem:goodplace}, for a class
$\varepsilon_v\in\cO_v^\times/\cO_v^{\times2}$ the pair
\[
  (H_v,K_{H,v})=(H_{x_v,v},\ \SO(M_{x_v})),\qquad
  x_v\in L_v,\quad Q(x_v)\in\varepsilon_v,
\]
is well defined up to conjugation by $K_v$; this is the
local model referred to in \S\ref{ss:main}.

If $d=2r$, then $H_v$ is the split group $\SO(2r-1)$ for
both classes $\varepsilon_v$. If $d=2r+1$, then $H_v$ is
an unramified form of $\SO(2r)$, which is split for one
of the two classes and non-split for the other, since
\[
  \det M_{x_v}=\det L_v\cdot Q(x_v)
  \quad\bmod F_v^{\times2}.
\]

\begin{definition}\label{def:admissible}
Fix a finite set $R$ of finite places of odd residue characteristic
where $L_v$ is unimodular, and a unit square class
$\varepsilon_v$ at each $v\in R$.
A rational line $Fx\subset V$ is \emph{$(R,\varepsilon)$-admissible}
if, for each $v\in R$, there exists $y_v\in F_vx\cap L_v$
with $Q(y_v)\in\varepsilon_v$.
The \emph{complexity} of any rational line $Fx$ is
\[
  \cpl(Fx)=\min_{0\ne w\in Fx\cap L}\lvert\Nm Q(w)\rvert .
\]
\end{definition}

If $Fx$ is $(R,\varepsilon)$-admissible, then
for each $v\in R$ there exists $k_{x,v}\in K_v$ carrying
$F_vx$ onto the model line $F_vx_v$. Consequently,
\[
  k_{x,v}\Hx(F_v)k_{x,v}^{-1}=H_v,
\]
and conjugation by $k_{x,v}$ identifies
$\Hx(F_v)\cap K_v$ with $K_{H,v}$.

\subsection{Standard Satake parameters}\label{ss:satake}

Let $H'$ be an unramified special orthogonal group in dimension
$m$ over a nonarchimedean local field $k$ of residue cardinality
$q$. Fix a hyperspecial subgroup $K'\subset H'(k)$. At a good
place we use this notation for either $G_v$ or $H_v$.

The \emph{standard Satake parameter} $S(\pi)$ of an irreducible
$K'$-spherical representation $\pi$ is the image of its Satake
class in the Frobenius coset of the $L$-group under the standard
representation of degree $N=2\lfloor m/2\rfloor$. We identify
this semisimple class in $\GL_N(\C)$ with its eigenvalue multiset
\[
  S(\pi)=
  \begin{cases}
    \{\beta_1^{\pm1},\dots,\beta_{N/2}^{\pm1}\},
      & H'\text{ split},\\
    \{\beta_1^{\pm1},\dots,\beta_{N/2-1}^{\pm1},1,-1\},
      & H'\text{ non-split}.
  \end{cases}
\]
The second case occurs only for even $m$, when the standard
image of the nontrivial Frobenius coset has determinant $-1$
in $\Or_N(\C)$.

The \emph{Satake exponent} is
\begin{equation}\label{eq:exponent}
  \expo(\pi)=\expo(S(\pi))
  =\max_{\beta\in S(\pi)}
    \bigl\lvert\log_q\lvert\beta\rvert\bigr\rvert.
\end{equation}
Thus $\pi$ is tempered if and only if $\expo(\pi)=0$.

\subsubsection*{The standard spherical parameter space}
Let $\widehat H'_{\mathrm{sph,u}}$ be the unitary $K'$-spherical
dual of $H'(k)$. Give
\[
  \sphdual{H'}=\{S(\pi):\pi\in\widehat H'_{\mathrm{sph,u}}\}
\]
the topology induced by the semisimple conjugacy classes in
$\GL_N(\C)$. For odd $m$ the standard parameter determines $\pi$,
and for even $m$ it determines $\pi$ up to the orthogonal outer
action. In the latter case we take $K'$ from a unimodular lattice
as in Lemma~\ref{lem:goodplace} and use the action of its full
orthogonal group.

By the Satake isomorphism \cite[\S2.2 and Lemma~3.1]{ST16},
the coefficients of the standard characteristic polynomial are
continuous Hecke eigenvalues. Thus the standard map
from the compact unitary spherical dual (modulo the outer action
in even dimension) is a continuous bijection onto the Hausdorff
space $\sphdual{H'}$, hence a homeomorphism. In particular,
$\expo$ is continuous and the tempered locus
$\sphdual{H'}^{\mathrm{temp}}=\{B\in\sphdual{H'}:\expo(B)=0\}$
is closed. For $H'=H_v$ we write $\sphdual{v}$ as in \S\ref{ss:main}.

\subsubsection*{Spherical Hecke transforms}
Normalize Haar measure by $\vol(K')=1$ and put
\[
  \Hecke(H',K')=C_c^\infty(K'\backslash H'(k)/K').
\]
Let $\Hstd(H',K')$ denote this algebra for odd $m$ and its
outer-invariant subalgebra for even $m$. For $h\in\Hstd(H',K')$,
the scalar by which $h$ acts on the line $\pi^{K'}$ depends
only on $S(\pi)$. Denote it by $\widehat h(S(\pi))$.

By the Satake isomorphism the full transforms separate spherical
representations, and their invariants under the finite outer
action separate its orbits. Thus the standard transforms separate
points of $\sphdual{H'}$. They contain the constants and satisfy
$\widehat{h^*}=\overline{\widehat h}$ on this space, so
Stone--Weierstrass gives uniform density in $C(\sphdual{H'})$.

\subsubsection*{Openness at tempered parameters with simple spectrum}
Write $\sphdual{H'}^{\mathrm{temp},*}$ for the tempered standard
parameters with pairwise distinct eigenvalues.

\begin{lemma}\label{lem:open-temp}
The set $\sphdual{H'}^{\mathrm{temp},*}$ is open in
$\sphdual{H'}$ and dense in $\sphdual{H'}^{\mathrm{temp}}$.
Its complement in the tempered locus pulls back to a Haar-null
set on the compact torus of unitary unramified characters.
\end{lemma}

\begin{proof}
Every $B\in\sphdual{H'}$ is stable, with multiplicities, under
$\iota(z)=1/\overline z$. Indeed, write $\widehat h(\chi)$ for
the transform of a spherical Hecke function $h$ at an unramified
inducing character $\chi$, using normalized induction. Then
\[
  \widehat{h^*}(\chi)
    =\overline{\widehat h(\overline\chi^{-1})}.
\]
This holds on the compact torus by unitarity of normalized
induction. Both sides are Laurent polynomials in the character
coordinates, so equality on the compact torus gives equality
everywhere. At a parameter of a unitary spherical representation
the left side is also
$\overline{\widehat h(\chi)}$. Separation by the Hecke transforms
therefore identifies the Satake classes of $\chi$ and
$\overline\chi^{-1}$. The displayed descriptions of $S(\pi)$
give the asserted symmetry, including the fixed eigenvalues
$1,-1$ in the non-split case.

Let $B_0\in\sphdual{H'}^{\mathrm{temp},*}$.
Around each eigenvalue choose
a small sector with radial range $e^{-\epsilon}<|z|<e^\epsilon$,
taking the sectors pairwise disjoint. Each sector is
$\iota$-invariant. By continuity of the roots of the characteristic
polynomial, every sufficiently close $B\in\sphdual{H'}$ has
exactly one eigenvalue in each sector, counted with multiplicity.
That eigenvalue must be fixed by $\iota$, hence has modulus one.
This proves openness in the unitary space.

On the compact torus it suffices to exclude
$\beta_i=\pm1$ and $\beta_i=\beta_j^{\pm1}$ for $i\ne j$
among the variable coordinates. These equations cut out a finite
union of translates of proper subtori. Their complement is dense
and has full Haar measure, also when $1,-1$ are forced eigenvalues.
Passing to the parameter space gives the density assertion.
\end{proof}

\subsection{Arthur parameters}\label{ss:arthur}

Let $G'$ be the special orthogonal group of a totally definite quadratic
space of dimension $m\ge4$ over $F$ which is quasi-split at every finite
place; by Lemma~\ref{lem:complement} both $G$ and every $\Hx$ are of this
kind. Let $N$ be as in \S\ref{ss:satake}. A \emph{global Arthur parameter}
for $G'$ is a formal unordered sum
\begin{equation}\label{eq:psi}
  \psi=\tau_1[b_1]\boxplus\cdots\boxplus\tau_k[b_k],\qquad
  \sum_in_ib_i=N,
\end{equation}
where each $b_i$ is a positive integer and each $\tau_i$
is a self-dual unitary cuspidal automorphic representation
of $\GL_{n_i}(\A)$. The pairs $(\tau_i,b_i)$ are
pairwise distinct.
Here $[b]=\Sym^{b-1}(\C^2)$ denotes the $b$-dimensional
irreducible algebraic representation of the Arthur
$\SL_2(\C)$. Its invariant bilinear form has symmetry
sign $(-1)^{b-1}$.
Writing $s(\tau_i)=+1$ or $-1$ according as $\tau_i$
is of orthogonal or symplectic type, the parity
condition is
\[
  s(\tau_i)(-1)^{b_i-1}
  =
  \begin{cases}
    -1,&m\text{ odd},\\
    +1,&m\text{ even}.
  \end{cases}
\]
The determinant condition is
\[
  \prod_i\omega_{\tau_i}^{b_i}
  =
  \begin{cases}
    1,&m\text{ odd},\\
    \chi_{G'},&m\text{ even},
  \end{cases}
\]
where $\omega_{\tau_i}$ denotes the central character
of $\tau_i$ and, in even dimension, $\chi_{G'}$ is
the quadratic idele class character associated with
the signed discriminant of the underlying quadratic
space; see \cite[\S1.4]{Art13}.
The parameter is \emph{generic} if $b_i=1$ for all $i$.
For a finite place $v$ at which all $\tau_i$ are unramified, $\psi$ has a
standard Satake parameter
\begin{equation}\label{eq:psiSatake}
  S(\psi_v)=\bigoplus_{i=1}^k
  S(\tau_{i,v})\otimes
  \mathrm{diag}\bigl(q_v^{\frac{b_i-1}{2}},q_v^{\frac{b_i-3}{2}},\dots,
  q_v^{-\frac{b_i-1}{2}}\bigr),
\end{equation}
where $S(\tau_{i,v})\in\GL_{n_i}(\C)$ is the Satake parameter of
$\tau_{i,v}$.
The diagonal matrix in \eqref{eq:psiSatake} is the
action of $\mathrm{diag}(q_v^{1/2},q_v^{-1/2})$
on $[b_i]$.

\begin{theorem}[Arthur, Ta\"ibi]\label{thm:taibi}
Let $G'$ be as above, and let $\pi$ be an irreducible
automorphic representation occurring in $L^2(\quot{G'})$.
\begin{enumerate}[label=\textup{(\alph*)}]
\item\label{taibi:a}
There exists a unique formal global Arthur parameter
$\psi=\psi_\pi$ for $G'$ such that
\[
  S(\pi_v)=S(\psi_v)
\]
at almost all finite places $v$.
At every finite place $v$, the local component $\pi_v$
occurs as an irreducible subquotient of a member of
the packet attached to the localization $\psi_v$,
with the orthogonal outer action understood when
$m$ is even.

\item\label{taibi:b}
Suppose $v$ is a finite place at which $G'$ is unramified
and $\pi_v$ is spherical with respect to a hyperspecial
subgroup. Then every $\tau_{i,v}$ occurring in $\psi$
is unramified, and $S(\pi_v)=S(\psi_v)$, with $S(\psi_v)$
given by \eqref{eq:psiSatake}.
\end{enumerate}
\end{theorem}

\begin{proof}
Since $G'$ is compact at every real place, its
automorphic spectrum is discrete and its archimedean
representations have regular algebraic infinitesimal
character. Furthermore, $G'$ is quasi-split at every
finite place and is a pure inner form of its quasi-split form.
Taking $S$ to be the set of all real places of $F$,
we therefore obtain Ta\"ibi's property~$(\star)$
\cite[\S3.1]{Taibi19}. Namely, $G'(F_v)$ admits
discrete series for every $v\in S$, and $G'$ is
quasi-split at every place $v\notin S$.

Our use of Arthur's classification relies on the local
intertwining results of \cite[Introduction]{AGIKMS} and on
the stabilization consequence of the weighted fundamental lemma
explained in \cite[\S1.14]{HD26}. Both works are preprints.
With these inputs, the classification of \cite{Art13} and
\cite[Theorem~4.0.1 and Remark~4.0.2]{Taibi19}
applies to the entire automorphic spectrum of $G'$.
In even dimension the classification is understood
modulo the local orthogonal outer actions.
It associates to $\pi$ a global Arthur parameter
whose localizations describe its local packet
membership. In particular, the standard Satake
parameters agree at almost all finite places.

The term \emph{subquotient} in \ref{taibi:a} reflects the fact
that for parameters unbounded on the Weil factor the packet is
defined by parabolic induction. The resulting representations
are not a priori irreducible \cite[\S2.5]{Taibi19}. For generic
global parameters we return to this point in \S\ref{ss:JZ}.

To establish uniqueness of the formal parameter,
associate with
$\psi=\boxplus_i\tau_i[b_i]$
the formal general linear cuspidal data
\[
  \boxplus_i\ \boxplus_{j=0}^{b_i-1}
  \tau_i|\det|^{(b_i-1)/2-j}.
\]
Equality of the standard Satake parameters at almost
all places determines these cuspidal data by strong
multiplicity one for general linear groups.
For a unitary cuspidal representation $\tau$ of
$\GL_n(\A)$ and $s\in\R$, the absolute value of the
central character of $\tau|\det|^s$ is $|\cdot|^{ns}$.
Thus each constituent determines both $\tau$ and $s$.
For each fixed $\tau$, the largest remaining exponent
$s$ determines a block $\tau[2s+1]$. Removing one
copy of the string $s,s-1,\ldots,-s$ and repeating
recovers all the Arthur blocks.
This proves \ref{taibi:a}.

For \ref{taibi:b}, put $k=F_v$ and fix a hyperspecial
subgroup $K\subset G'(k)$ with $\pi_v^K\ne0$.
For a local Arthur parameter $\eta$ write
\[
  \phi_\eta(w)=
  \eta\!\left(w,
    \begin{pmatrix}|w|^{1/2}&0\\0&|w|^{-1/2}\end{pmatrix}
  \right)
  \qquad (w\in WD_k),
\]
where $WD_k=W_k\times\SL_2(\C)$ and $|w|$ is taken
on the Weil factor. Unramifiedness means triviality
on inertia and on the Deligne $\SL_2$. The Arthur
$\SL_2$ may act nontrivially.
We say that $\eta$ is bounded on the Weil factor if
$(\Std\circ\eta)(W_k)$ is relatively compact.

First assume that $\psi_v$ is bounded on the Weil factor.
The strategy is to construct a $K$-spherical member of
the Langlands packet $\Pi_{\phi_{\psi_v}}$ and identify
it with $\pi_v$ by the inclusion
$\Pi_{\phi_{\psi_v}}\subseteq\Pi_{\psi_v}$
and uniqueness of the spherical member of the Arthur
packet, up to the orthogonal outer action.
We first verify that this uniqueness statement applies
to the given hyperspecial subgroup $K$. Even when
$G'_k$ is quasi-split, the local pure twist can be nontrivial.
As in \cite[Remark~3.1.3 and \S3.3]{Taibi19}, the underlying
packet is transported from the quasi-split group by a
$k$-isomorphism. The resulting Whittaker datum need not
be compatible with the given $K$.

The underlying packet is invariant under $G'_{\mathrm{ad}}(k)$,
with the orthogonal outer action understood. In odd dimension
this is inner conjugation. In even dimension every adjoint
element lifts to a proper similitude by Hilbert's Theorem~90,
since the kernel of $\mathrm{GSO}\to G'_{\mathrm{ad}}$ is
$\mathbf G_m$. Such conjugation commutes with the orthogonal
outer action up to inner conjugation. In the endoscopic
character identity \cite[\S2.5, (2)]{Taibi19}, take
$s=s_{\psi_v}$, the image of $-I$ in the Arthur $\SL_2$.
Since $s_{\psi_v}^2=1$, the spectral side is the sum of the
packet characters with their multiplicities. By
\cite[Corollary~3.7 and Remark~3.8]{Xu16}, applied to
$\SO\subset\mathrm{GSO}$ with trivial twisting automorphism,
conjugating the test function by a proper similitude multiplies
its endoscopic transfer by a nonzero scalar in the space of
stable orbital integrals. Thus the sum of characters changes
by a scalar. Linear independence of irreducible characters,
averaged over the outer orbits, shows that conjugation
permutes the outer orbits occurring in the packet.

By the transitivity recalled before
\cite[Lemma~4.1.1]{Taibi17}, we may therefore conjugate
$(\pi_v,K)$ together so that $K$ is compatible with the
Whittaker datum. This preserves the standard Satake class.
Indeed, after an inner conjugation the adjoint element preserves
a rational Borel pair and hence acts trivially on its torus.
It therefore preserves the unramified inducing character.
Ta\"ibi's lemma now shows that $\psi_v$ is unramified and
that its packet contains a unique $K$-spherical member up to
the outer action. The lemma includes the non-split unramified
even groups and dimension four.
By \cite[Proposition~7.4.1]{Art13},
\[
  \Pi_{\phi_{\psi_v}}\subseteq\Pi_{\psi_v}.
\]
Put $\phi=\phi_{\psi_v}$. We identify the spherical
member of $\Pi_\phi$. The tempered inducing parameter
in the Langlands decomposition of $\phi$ is unramified.
Its Frobenius class has a representative in the
Frobenius coset of the dual torus of a rational Borel.
The corresponding tempered packet on the Levi contains
the spherical constituent of the unitary unramified
principal series. Indeed, apply
\cite[Theorem~2.1(4)]{Ato17} successively to the
reciprocal character pairs, using the unramified
correspondence for the general linear factors and
for the residual torus, if present.
For a non-split even group the remaining anisotropic
$\SO(2)$ contributes the eigenvalues $1,-1$ in the
standard Frobenius coset, as in \S\ref{ss:satake}.

Group equal positive exponents into a single general
linear block and restore the positive real twist
of the tempered inducing representation.
By \cite[Theorem~2.1(5)]{Ato17} the Langlands quotient
of the resulting standard module belongs to $\Pi_\phi$.
To see that the spherical line maps nontrivially to
this quotient, realize the standard module as a direct
summand of the unramified principal series by induction
in stages. The standard intertwiner to the opposite
parabolic restricts to the intertwiner on this summand,
as is seen from its integral in the positive chamber.
Its image on the summand realizes the Langlands quotient
\cite[Theorem~3.2]{BJ16}.
With compatible Haar measures the scalar on the spherical
line is given by \cite[Theorem~3.1]{Cas80}.
The product runs over the positive roots in the
unipotent radical, on whose coroots the real inducing
exponent is strictly positive. Thus all factors
are finite and nonzero, even if the unitary character
on the Levi is singular. When the Levi is the whole
group no intertwining is needed.

Hence $\Pi_\phi$ contains the $K$-spherical member
with Satake class $\phi(\mathrm{Frob}_v)$.
Uniqueness in $\Pi_{\psi_v}$ gives
\[
  S(\pi_v)=\Std\bigl(\phi_{\psi_v}(\mathrm{Frob}_v)\bigr).
\]

In general, by \cite[\S1.5]{Art13} and
\cite[\S2.5]{Taibi19}, $\pi_v$ is a subquotient of
a normalized induction $i_P^{G'}(\chi\otimes\sigma_M)$.
Here $P=MU$ is chosen in good position with respect
to $K$, $\sigma_M$ belongs to a packet for a parameter
$\eta_M$ bounded on the Weil factor, and $\chi$ is
an unramified twist. The twisted Levi parameter maps
to $\psi_v$ under the Levi $L$-embedding.

By exactness of normalized induction we may choose
an irreducible inducing constituent for which $\pi_v$
is still a subquotient. Put $K_M=K\cap M(k)$. Exactness of $K$-invariants
and the Iwasawa decomposition give
\[
  0\ne i_P^{G'}(\chi\otimes\sigma_M)^K
  \simeq (\chi\otimes\sigma_M)^{K_M}.
\]
Thus every inducing factor is spherical, and the
displayed space is one-dimensional. Apply the
bounded case to the special orthogonal factor when
present, using the unramified correspondence for
tori in dimension two. For a general linear factor
the packet is the singleton attached to the
specialized Langlands parameter. Specialization
leaves inertia and the Deligne $\SL_2$ unchanged,
so $\eta_M$ and hence $\psi_v$ are unramified.
By compatibility of the normalized Satake isomorphism
with parabolic induction, the Hecke character on
the displayed line is obtained by mapping the
twisted Levi Satake class into the $L$-group of $G'$.
This gives the same formula for $S(\pi_v)$, since
$\pi_v^K$ is a nonzero subquotient of that line.

Finally, by localization \cite[\S2.6]{Taibi19},
\[
  \Std\circ\psi_v
  \simeq
  \bigoplus_i \phi_{\tau_{i,v}}\boxtimes
  \Sym^{b_i-1}(\C^2),
\]
where the symmetric powers refer to the Arthur
$\SL_2$. Each $\phi_{\tau_{i,v}}$ is therefore
unramified, so each $\tau_{i,v}$ is unramified.
Evaluating the specialization at Frobenius gives
\eqref{eq:psiSatake}. In the non-split unramified
even case we take the standard image of the full
Frobenius coset element, as in \S\ref{ss:satake}.
The resulting class is invariant under orthogonal
outer conjugacy.
\end{proof}

In even dimension, the multiplicity formula is
formulated modulo the local orthogonal outer actions.
This ambiguity concerns the parametrization of the
automorphic spectrum, not the automorphic
representations themselves. We always work with
actual automorphic realizations: a fixed irreducible
subspace $\Pi\subset L^2(\quot{G})$ for the ambient
representation, and full isotypic subspaces of
$L^2(\quot{\Hx})$ for the smaller group.
The standard Arthur and Satake parameters are
invariant under the orthogonal outer actions.
Thus neither the outer ambiguity nor possible
automorphic multiplicities affect the arguments below.

When $\psi_\pi$ is generic we write
$\Std(\pi)=\tau_1\boxplus\cdots\boxplus\tau_k$ for the corresponding isobaric
automorphic representation of $\GL_N(\A)$, the \emph{standard transfer} of
$\pi$. For $\Pi$ on $G$ and $\sigma$ on $\Hx$, both with generic parameters,
\[
  L(s,\Pi\times\sigma)=L(s,\Std(\Pi)\times\Std(\sigma))
  =\prod_{i,j}L(s,\tau_i\times\tau'_j)
\]
is the Rankin--Selberg $L$-function of the transfers; the factors of
$\Std(\Pi)$ are of symplectic type and those of $\Std(\sigma)$ of orthogonal
type if $d$ is odd, and conversely if $d$ is even.

We now characterize genericity by the Satake exponent at one
spherical place.

\begin{lemma}\label{lem:exponent}
Let $\pi$ be an irreducible automorphic representation
of $G'$ with global Arthur parameter \eqref{eq:psi}.
Suppose that $v$ is a finite place at which $G'$ is
unramified and $\pi_v$ is spherical with respect to
a hyperspecial subgroup. Then
\[
  \expo(\pi_v)
  \geq \max_{1\leq i\leq k}\frac{b_i-1}{2}.
\]
In particular, if $\expo(\pi_v)<\tfrac12$, then
$\psi_\pi$ is generic.
\end{lemma}

\begin{proof}
By Theorem~\ref{thm:taibi}\ref{taibi:b}, every
$\tau_{i,v}$ is unramified, and the eigenvalues of
$S(\pi_v)$ are given by \eqref{eq:psiSatake}.

Fix $i$, and write
\[
  S(\tau_{i,v})
  =\{\alpha_{i,1},\dots,\alpha_{i,n_i}\}.
\]
Since $\tau_i$ has unitary central character,
\[
  \prod_{j=1}^{n_i}|\alpha_{i,j}|=1.
\]
Hence there exists $j$ such that
$|\alpha_{i,j}|\geq1$.
By \eqref{eq:psiSatake},
$\alpha_{i,j}q_v^{(b_i-1)/2}$ is an eigenvalue
of $S(\pi_v)$. Consequently,
\[
  \expo(\pi_v)
  \geq
  \log_{q_v}
  \left|\alpha_{i,j}q_v^{(b_i-1)/2}\right|
  \geq \frac{b_i-1}{2}.
\]
Taking the maximum over $i$ proves the inequality.
If $\expo(\pi_v)<\tfrac12$, then $b_i<2$ for every
$i$. Since the $b_i$ are positive integers, they
are all equal to one. Thus $\psi_\pi$ is generic.
\end{proof}

\begin{lemma}\label{lem:LRS}
Let $\pi$ be an irreducible automorphic representation
of $G'$ with generic global Arthur parameter, and let
$v$ be as in Lemma~\ref{lem:exponent}.
Write $N$ for the degree of the standard representation
of the $L$-group of $G'$. Then
\[
  \expo(\pi_v)
  \leq \frac12-\frac1{N^2+1}
  <\frac12.
\]
\end{lemma}

\begin{proof}
Since $\psi_\pi$ is generic, it has the form
\[
  \psi_\pi=\boxplus_{i=1}^k\tau_i,
  \qquad
  \sum_{i=1}^k n_i=N.
\]
By Theorem~\ref{thm:taibi}\ref{taibi:b}, every
$\tau_{i,v}$ is unramified and
\[
  S(\pi_v)=\bigoplus_{i=1}^k S(\tau_{i,v}).
\]

For $n_i\geq2$, the bound of Luo, Rudnick and Sarnak
\cite{LRS99}, applied to $\tau_i$ and its
contragredient, gives
\[
  q_v^{-\frac12+\frac1{n_i^2+1}}
  \leq|\alpha|
  \leq q_v^{\frac12-\frac1{n_i^2+1}}
\]
for every eigenvalue $\alpha$ of $S(\tau_{i,v})$.
The same inequality holds for $n_i=1$, since a
unitary Hecke character has Satake eigenvalue of
absolute value one.

Thus, using $n_i\leq N$,
\[
  \left|\log_{q_v}|\alpha|\right|
  \leq \frac12-\frac1{n_i^2+1}
  \leq \frac12-\frac1{N^2+1}.
\]
Taking the maximum over the eigenvalues of $S(\pi_v)$
proves the assertion.
\end{proof}

Thus at any place as in Lemma~\ref{lem:exponent},
$\psi_\pi$ is generic if and only if $\expo(\pi_v)<\tfrac12$.
For the ambient representation $\Pi$, Lemma~\ref{lem:LRS}
gives the bound needed in Section~\ref{sec:local} without assuming
temperedness.

\subsection{Admissible lines}\label{ss:lines}

Recall Definition~\ref{def:admissible}.
Since $Q(L)$ is contained in a fixed fractional ideal
of $F$, the nonzero values of $\lvert\Nm Q(w)\rvert$
for $w\in L$ have bounded denominator.
By total definiteness, the minimum defining
$\cpl(Fx)$ therefore exists and is positive.

\begin{lemma}\label{lem:lines}
Let $R$ be a finite set of finite places of odd residue
characteristic at which $L$ is unimodular, and let
$\varepsilon=(\varepsilon_v)_{v\in R}$ be a choice
of unit classes.
\begin{enumerate}[label=\textup{(\alph*)}]
\item\label{lines:a}
Infinitely many rational lines in $V$ are
$(R,\varepsilon)$-admissible, even after imposing
nonempty open conditions on the local lines at
finitely many additional places.

\item\label{lines:b}
For every $T>0$, there are only finitely many rational
lines $Fx\subset V$ with $\cpl(Fx)\leq T$.
\end{enumerate}
Consequently, there are $(R,\varepsilon)$-admissible
lines of arbitrarily large complexity, even subject
to the additional local conditions in \ref{lines:a}.
\end{lemma}

\begin{proof}
\ref{lines:a}
For each $v\in R$, Lemma~\ref{lem:goodplace}\ref{gp:a} gives
$x_v\in L_v$ with $Q(x_v)\in\varepsilon_v$. For a uniformizer
$\varpi_v$ and $y\in x_v+\varpi_v L_v$ we have
\[
  Q(y)/Q(x_v)\in1+\varpi_v\cO_v\subset\cO_v^{\times2},
\]
since the residue characteristic is odd. Projectivizing the
coset gives a nonempty open set of admissible local lines.
Weak approximation on $\mathbb P(V)$ meets these conditions
and any additional ones in \ref{lines:a}. At a further place
we may avoid any given finite set of lines, proving infinitude.

\ref{lines:b}
Fix a fractional ideal $\mathfrak n$ containing $Q(L)$. For
$0\ne w\in L$ with $|\Nm Q(w)|\leq T$, the integral ideal
$(Q(w))\mathfrak n^{-1}$ has norm at most $T/N(\mathfrak n)$.
Thus only finitely many principal ideals $(Q(w))$ occur.
The totally positive generators of each differ by totally
positive units. Since $\cO^{\times,+}/(\cO^\times)^2$ is finite
by Dirichlet's unit theorem, the values $Q(w)$ lie in finitely
many classes modulo squares of units.

Choose representatives $a_1,\ldots,a_h$ for these
classes. If $Q(w)=u^2a_j$ with $u\in\cO^\times$,
then $u^{-1}w\in L$ spans the same line and has
quadratic value $a_j$. For each $j$, the equation
$Q(z)=a_j$ implies
\[
  (\mathrm{Tr}_{F/\Q}\circ Q)(z)
  =\mathrm{Tr}_{F/\Q}(a_j).
\]
Since $\mathrm{Tr}_{F/\Q}\circ Q$ is positive definite,
this equation defines a compact ellipsoid in
$V\otimes_{\Q}\R$, which meets the lattice $L$ in
finitely many points. Every line of complexity at
most $T$ therefore has a representative in a fixed
finite set. The last assertion follows from
\ref{lines:a} and \ref{lines:b}.
\end{proof}

\section{Effective equidistribution of stabilizer orbits}
\label{sec:equi}

Let $V$ be a totally positive definite quadratic space of
dimension $d\geq5$ over a totally real field $F$, and fix an
$\cO$-lattice $L\subset V$. We do not assume \ref{H2}.
For $0\ne x\in V(F)$, the inclusion $\Hx=\SO(x^\perp)\hookrightarrow
G=\SO(V)$ identifies $\quot{\Hx}$ with a closed subspace of
$\quot{G}$. Both quotients are compact and carry their invariant
probability measures.

Uniformity under compact translation will allow us to use a fixed
test function as the line varies in Section~\ref{sec:selection}.

\subsection{Statement}\label{ss:equi-statement}

Fix an $F$-basis of $V$, so that $G\subset\SL_d$ and the
reference lattice is $L_0=\cO^d$. Put
$\widehat{\cO}=\prod_{v<\infty}\cO_v$. For positive integers $m$,
the groups
\[
  K(m)=\{k\in G(\A_f)\cap\SL_d(\widehat{\cO}):
                k\equiv I_d\pmod{m\widehat{\cO}}\}
\]
form a neighbourhood basis of the identity in $G(\A_f)$.
By $C^\infty(\quot{G})$ we mean functions smooth at infinity
and right invariant under some open subgroup of $G(\A_f)$.
For such a function $\phi$, let $\ell(\phi)$ be the least
$m\geq1$ for which $\phi$ is right $K(m)$-invariant.

Fix a basis $X_1,\ldots,X_s$ of the Lie algebra of $G(F_\infty)$,
acting by right differentiation. Put
\begin{equation}\label{eq:test-size}
  \Sob(\phi)=\ell(\phi)\|\phi\|_{C^1},\qquad
  \|\phi\|_{C^1}=\|\phi\|_\infty+\max_i\|X_i\phi\|_\infty.
\end{equation}
The compact subgroup
\[
  K_0=G(F_\infty)\times
      \prod_{v<\infty}\mathrm{Stab}_{G(F_v)}(L_v)
      \subset G(\A)
\]
has local factor $K_v$ at every good place $v$.

\begin{theorem}\label{thm:equi}
There exist constants $\delta>0$ and $C>0$,
depending only on the fixed ambient data, such that
for every nonzero $x\in V(F)$, every $g_0\in K_0$
and every $\phi\in C^\infty(\quot{G})$,
\[
  \left|
    \int_{\quot{\Hx}}\phi(hg_0)\,dh
    -
    \int_{\quot{G}}\phi(g)\,dg
  \right|
  \leq
  C\,\cpl(Fx)^{-\delta}\Sob(\phi).
\]
Here $\Sob(\phi)$ is defined in
\eqref{eq:test-size}.
\end{theorem}

The estimate of \cite[Corollary~2.3]{ELMW25} compares the images
of the two spin quotients. To average this estimate over spinor
components we need uniformity under translation by $h\in\Hx(\A)$.
The key point is that $h$ fixes $Fx$ pointwise. This lets us move
$h$ into a fixed compact set by a rational isometry while changing
the complexity of the line by at most a fixed factor
(Proposition~\ref{prop:translated-spin}).

\subsection{Equidistribution on the spin image}
\label{ss:ELMW}

Let $\rho:\widetilde G=\Spin(V)\to G$ be the spin
covering. For $0\ne x\in V(F)$, put
$\widetilde H_x=\Spin(x^\perp)\subset\widetilde G$.
This is the inverse image of $\Hx$ under $\rho$.
Write
\[
  G(\A)^+=\rho(\widetilde G(\A)),\qquad
  \Hx(\A)^+=\rho(\widetilde H_x(\A)).
\]
Denote the images of $\quot{\widetilde G}$ and
$\quot{\widetilde H_x}$ in $\quot{G}$ by
\[
  X_G^0=\{G(F)s:s\in G(\A)^+\},\qquad
  Y_x=\{G(F)s:s\in\Hx(\A)^+\}.
\]
Let $\nu_G^0$ and $\nu_x$ be the respective
push-forwards of the invariant probability measures.
In particular, $Y_x\subset X_G^0$.

\begin{proposition}\label{prop:spin-equi}
Put $\delta=1/A_3$, where $A_3$ is the constant
in \cite[Corollary~2.3]{ELMW25} for dimension $d$
and field degree $[F:\Q]$.
For every $0\ne x\in V(F)$ and
$\phi\in C^\infty(\quot{G})$, we have
\[
  \left|
    \int_{Y_x}\phi\,d\nu_x
    -\int_{X_G^0}\phi\,d\nu_G^0
  \right|
  \ll \cpl(Fx)^{-\delta}\Sob(\phi),
\]
with an implied constant depending only on the
fixed ambient data.
\end{proposition}

\begin{proof}
Choose a positive integer $b$ such that $Q_0=bQ$
has integral coefficients in the basis fixed in
\S\ref{ss:equi-statement}.
Scaling preserves the orthogonal groups and
identifies their spin coverings.
We apply \cite[\S2.1]{ELMW25} with $n=d$
and the integral, totally definite form $Q_0$.
For $W=Fx$, the pointwise stabilizer of $W$ in
$\Spin(V,Q_0)$ is $\widetilde H_x$, and
$\operatorname{codim}_V W=d-1\geq4$.

The inclusion $G\hookrightarrow\SL_d$ induces an
embedding of $\quot{G}$ into
$\SL_d(F)\backslash\SL_d(\A)$, since
$\SL_d(F)\cap G(\A)=G(F)$ and $\quot{G}$ is compact.
Under this embedding the two spaces in
\cite[Corollary~2.3]{ELMW25}
are $X_G^0$ and $Y_x$, with the probability
measures just defined.

The minimum in that corollary is
\[
  D_{L_0,Q_0}(Fx)=
  \min_{0\ne w\in Fx\cap L_0}
                    |\Nm Q_0(w)|.
\]
Choose a positive integer $a$ such that
\[
  aL_0\subseteq L\subseteq a^{-1}L_0.
\]
Multiplication by $a$ carries each lattice into
the other. Since $Q(aw)=a^2Q(w)$, we obtain
\[
  |\Nm a|^{-2}\cpl(Fx)
  \leq \frac{D_{L_0,Q_0}(Fx)}{|\Nm b|}
  \leq |\Nm a|^2\cpl(Fx).
\]
Thus $D_{L_0,Q_0}(Fx)\asymp\cpl(Fx)$
uniformly in $x$.

Put $m=\ell(\phi)$ and let $U(m)$ be the principal congruence
subgroup of $\SL_d(\widehat{\cO})$ modulo $m\widehat{\cO}$.
Then $\widetilde K(m)=\rho^{-1}(K(m))$ is compact open in
$\widetilde G(\A_f)$. Indeed, it is open by continuity, and its
local factors are compact since $\rho$ is finite. Outside a finite
set containing the places dividing $m$, the cover extends to a
finite morphism of integral models. By the valuative criterion,
any local lift of an integral point is then integral. Thus the
local factors are the integral subgroups almost everywhere.

The congruence condition in \cite[\S1.1]{ELMW25} is imposed
in the matrix image (see also \cite[\S3.1]{ELMW25} over $\Q$).
Since
\[
  \rho(\widetilde K(m))
   =\rho(\widetilde G(\A_f))\cap U(m)\subseteq K(m),
\]
the restriction of $\phi$ to $X_G^0$ has level at most $m$.
At infinity $d\rho$ identifies the real Lie algebras, so the
two bases of differentiation differ by a fixed change of basis.
The $C^1$-norm of the restriction is therefore $\ll\|\phi\|_{C^1}$.

Write $Q_0(z)=\sum_{i\le j}c_{ij}z_iz_j$ in the
fixed coordinates and put
$h_\infty(Q_0)=\prod_{v\mid\infty}\max_{i\le j}|c_{ij}|_v$.
With these conventions, \cite[Corollary~2.3]{ELMW25}
gives
\[
  \begin{aligned}
  &\left|\int_{Y_x}\phi\,d\nu_x
    -\int_{X_G^0}\phi\,d\nu_G^0\right|\\
  &\qquad\ll D_{L_0,Q_0}(Fx)^{-1/A_3}
     \bigl(|\disc(F)|\,h_\infty(Q_0)\bigr)^{A_3}
     m\|\phi\|_{C^1}.
  \end{aligned}
\]
The field and form are fixed. The comparison of
minima above and $m\|\phi\|_{C^1}=\Sob(\phi)$
give the assertion.
\end{proof}

\subsection{Translated spin orbits}
\label{ss:translated-spin}

We use the following consequence of compactness for both $L_0$
and $L$. For a lattice $M$ write $\widehat M=\prod_{v<\infty}M_v$.
Given a compact $B\subset G(\A)$, there is a positive integer $c$
such that
\[
  c t_f\widehat M\subseteq\widehat M,\qquad c t_f^{-1}\widehat M\subseteq\widehat M
  \qquad(t\in B).
\]
Indeed, the sets on which these inclusions hold for a given $c$
are open and cover $G(\A)$ as $c$ varies. Take a common multiple
of the integers in a finite subcover of $B$.

Write $R_t\phi(z)=\phi(zt)$ for right translation.

\begin{lemma}\label{lem:compact-test}
For any compact subset $B\subset G(\A)$,
\[
  \Sob(R_t\phi)\ll_B\Sob(\phi)
  \qquad(t\in B,\ \phi\in C^\infty(\quot{G})).
\]
\end{lemma}

\begin{proof}
Choose $c$ as above for $M=L_0$, so that $ct_f$ and $ct_f^{-1}$
have integral entries. If $m=\ell(\phi)$ and $k=I_d+c^2mZ\in K(c^2m)$
with $Z\in\operatorname{Mat}_d(\widehat{\cO})$, then
\[
  t_f^{-1}kt_f
  =I_d+m(c t_f^{-1})Z(c t_f)\in K(m).
\]
Thus $K(c^2m)\subseteq t_f K(m)t_f^{-1}$, which fixes $R_t\phi$.
Hence $\ell(R_t\phi)\leq c^2m$.

At infinity,
\[
  X_i(R_t\phi)
  =R_t\bigl((\operatorname{Ad}(t_\infty^{-1})X_i)
            \phi\bigr).
\]
The coefficients of these Lie algebra elements
in the fixed basis are uniformly bounded on $B$.
Consequently,
\[
  \|R_t\phi\|_{C^1}\ll_B\|\phi\|_{C^1}.
\]
Combining the two bounds proves the lemma.
\end{proof}

\begin{proposition}\label{prop:translated-spin}
For $0\ne x\in V(F)$, $h\in\Hx(\A)$,
$g_0\in K_0$ and $\phi\in C^\infty(\quot{G})$,
we have
\[
\begin{aligned}
  &\left|
    \int_{Y_x}\phi(zhg_0)\,d\nu_x(z)
    -\int_{X_G^0}\phi(zhg_0)\,d\nu_G^0(z)
  \right|\\
  &\qquad\ll \cpl(Fx)^{-\delta}\Sob(\phi),
\end{aligned}
\]
with $\delta$ as in Proposition~\ref{prop:spin-equi}
and an implied constant independent of $x,h,g_0$
and $\phi$.
\end{proposition}

\begin{proof}
By compactness of $\quot{G}$, fix a compact set
$B\subset G(\A)$ such that
\[
  G(\A)=G(F)B.
\]
Choose $\gamma\in G(F)$ such that $t=\gamma h\in B$,
and put $y=\gamma x$.

The denominators of $\gamma$ on $V$ need not be uniformly bounded.
On $Fx$, however, $\gamma$ agrees with $t$ since $h$ fixes $Fx$
pointwise. Similarly $\gamma^{-1}$ agrees with $t^{-1}$ on $Fy$.
Choose a common denominator $a$ for $t_f$ and $t_f^{-1}$ relative
to $L$, uniformly for $t\in B$.
Using $V(F)\cap\widehat L=L$ in $V(\A_f)$, we get
\[
  a\gamma(Fx\cap L)\subseteq Fy\cap L,\qquad
  a\gamma^{-1}(Fy\cap L)\subseteq Fx\cap L.
\]
As $\gamma$ is an isometry, it follows that
\begin{equation}\label{eq:translated-complexity}
  |\Nm a|^{-2}\cpl(Fx)
  \leq\cpl(Fy)\leq|\Nm a|^2\cpl(Fx).
\end{equation}

Conjugation by $\gamma$ takes $\Hx(\A)^+$ onto
$H_y(\A)^+$ and preserves $G(\A)^+$.
Indeed, the isometry $\gamma$ induces the
corresponding $F$-isomorphisms of spin groups,
compatible with the covering maps.
The resulting maps of adelic quotients preserve
the invariant probability measures.

For $s\in G(\A)^+$ we have
\[
  G(F)s h g_0
  =G(F)(\gamma s\gamma^{-1})t g_0.
\]
Consequently, the two integrals in the statement
are respectively
\[
  \int_{Y_y}R_{t g_0}\phi\,d\nu_y,\qquad
  \int_{X_G^0}R_{t g_0}\phi\,d\nu_G^0.
\]
Proposition~\ref{prop:spin-equi} bounds their
difference in absolute value by
\[
  \ll \cpl(Fy)^{-\delta}\Sob(R_{t g_0}\phi)
  \ll \cpl(Fx)^{-\delta}\Sob(\phi),
\]
where the last bound follows from
\eqref{eq:translated-complexity}
and Lemma~\ref{lem:compact-test} applied to
the fixed compact set $BK_0$.
\end{proof}

\subsection{Spinor norms and components}\label{ss:spinor}

For a nondegenerate quadratic space $W$ over $F$
and a place $v$, let
\[
  \theta_{W,v}\colon
  \SO(W)(F_v)\longrightarrow F_v^\times/F_v^{\times2}
\]
denote the spinor norm.
Its kernel is the image of $\Spin(W)(F_v)$ under
the natural isogeny.
By Cartan--Dieudonn\'e, every element is a product of pairs
of reflections. For the form $Q_W$ on $W$ the spinor norm of
$\tau_z\tau_{z'}$ is the square class of $Q_W(z)Q_W(z')$.
Reflections in vectors of $x^\perp$ extend to $V$ by fixing $x$,
so $\theta_{V,v}|_{\Hx(F_v)}=\theta_{x^\perp,v}$.

\begin{lemma}\label{lem:spinor}
Let $x\in V(F)$ be nonzero.
\begin{enumerate}[label=\textup{(\alph*)}]
\item\label{sp:a}
We have
\[
  G(\A)^+
  =\{g\in G(\A):\theta_{V,v}(g_v)=1
                     \text{ for every }v\}
\]
and
\[
  \Hx(\A)^+=\Hx(\A)\cap G(\A)^+.
\]
In particular, $G(\A)^+$ and $\Hx(\A)^+$ are
closed normal subgroups, and the corresponding
quotient groups are abelian of exponent dividing two.

\item\label{sp:b}
We have
\[
  G(\A)=\Hx(\A)G(\A)^+.
\]
\end{enumerate}
\end{lemma}

\begin{proof}
\ref{sp:a}
An element of $G(\A)$ lifts locally everywhere precisely when
all its spinor norms are trivial. Such lifts are integral almost
everywhere by the valuative argument in Proposition~\ref{prop:spin-equi},
so they form an adelic lift. Applying the same argument to $x^\perp$
and using compatibility gives the second equality. The assertions
about closedness and the quotients follow since the spinor norms
are continuous homomorphisms to square-class groups.

\ref{sp:b}
Over a nonarchimedean local field $k$ of characteristic zero
the spinor norm is surjective in dimension at least three.
Indeed, choose a nondegenerate ternary subspace $T$ and put
$B=C^+(T)$. Under $\SO(T)(k)\simeq B^\times/k^\times$
the spinor norm is the reduced norm modulo squares.
For the quaternion algebra $B$ we have
$\operatorname{nrd}(B^\times)=k^\times$ by \cite[Lemma~13.4.9]{Voi21}.
Extending isometries of $T$ by the identity on its
orthogonal complement proves the desired
surjectivity.
This argument applies also at dyadic places.

Given $g\in G(\A)$, we seek $h\in\Hx(\A)$ with
$\theta_{x^\perp,v}(h_v)=\theta_{V,v}(g_v)$ at every place.
At real places both norms are trivial by definiteness, so take
$h_v=1$. At finite places local solutions exist by the preceding
argument since $\dim x^\perp=d-1\geq4$.

It remains to choose $h_v$ integral almost everywhere.
Outside a finite set the residue characteristic is odd,
$L_v$ is unimodular, $g_v\in\SO(L_v)$ and $x$ is a unit vector
of $L_v$. Every isometry $u$ of $L_v$ is then a product
of reflections in unit vectors. Indeed, for a unit vector $e$,
the argument of Lemma~\ref{lem:goodplace}\ref{gp:c} carries
$ue$ to $e$ by one or two such reflections. Composing $u$ with
these reflections gives an isometry fixing $e$, so we may induct
on the rank of the lattice by passing to the unimodular complement
of $e$. In rank one the only isometries are $\pm1$, and
$-1=\tau_e$.
Since $\det g_v=1$, the number of reflections for $g_v$ is even.
Hence $\theta_{V,v}(g_v)$ is
represented by a unit $u_v$.

By Lemma~\ref{lem:goodplace}\ref{gp:b} the lattice
$M_v=x^\perp\cap L_v$ is unimodular. Part~\ref{gp:a} of that
lemma gives $z,z'\in M_v$ with $Q(z)=1$ and $Q(z')=u_v$.
Then $h_v=\tau_z\tau_{z'}\in\SO(M_v)$ has spinor norm $[u_v]$.
These integral choices almost everywhere give $h\in\Hx(\A)$,
and \ref{sp:a} yields $h^{-1}g\in G(\A)^+$.
\end{proof}

For $J=G$ or $\Hx$, the subgroup $J(F)J(\A)^+$ is normal
in $J(\A)$ because $J(\A)/J(\A)^+$ is abelian.
Let $p:J(\A)\to\quot{J}$ be the quotient map. The set
$p(J(\A)^+)$ is the continuous image of the compact adelic
quotient of the spin cover, hence closed. Its full preimage
$p^{-1}(p(J(\A)^+))=J(F)J(\A)^+$ is therefore closed.
Thus the component groups
\[
  \mathcal C_G=G(F)G(\A)^+\backslash G(\A),\qquad
  \mathcal C_x=\Hx(F)\Hx(\A)^+\backslash\Hx(\A)
\]
are Hausdorff. They are compact as continuous images of
$\quot{G}$ and $\quot{\Hx}$, respectively, and abelian of
exponent dividing two. We give both groups Haar probability
measure. Lemma~\ref{lem:spinor}\ref{sp:a} gives a continuous
homomorphism $p_x:\mathcal C_x\to\mathcal C_G$ induced by
inclusion, and part~\ref{sp:b} gives surjectivity.

\subsection{Proof of Theorem~\ref{thm:equi}}
\label{ss:equi-proof}

Write $N=J(\A)^+$ for $J=G$ or $\Hx$. The identity fibre $Z$
of $\quot{J}\to\mathcal C_J$ is $X_G^0$ or $Y_x$, respectively,
with its probability measure $\nu$ from \S\ref{ss:ELMW}.
For $t\in J(\A)$ write $\bar t$ for its class in $\mathcal C_J$.
The fibre over $\bar t$ is $Zt=\{J(F)tn:n\in N\}$ since $Nt=tN$.
Normality also gives $N$-invariance of the translate of $\nu$ by $t$.
As the unique invariant probability measure on this $N$-orbit,
it depends only on $\bar t$.

For $f\in C(\quot{J})$ put $F_f(\bar t)=\int_Z f(zt)\,d\nu(z)$.
This is continuous by compactness of $Z$ and the quotient
topology. For $a\in J(\A)$ we have
$F_{R_a f}(\bar t)=F_f(\bar t\bar a)$.
Thus $f\mapsto\int_{\mathcal C_J}F_f(c)\,dc$ defines a right
$J(\A)$-invariant probability measure by Haar invariance on
$\mathcal C_J$. It is therefore the given probability measure
on $\quot{J}$.

Fix $\phi\in C^\infty(\quot{G})$ and $g_0\in K_0$. Write
\[
\begin{aligned}
  A_\phi(\bar g)&=\int_{X_G^0}\phi(zg)\,d\nu_G^0(z),\\
  B_{\phi,g_0}(\bar h)&=\int_{Y_x}\phi(zhg_0)\,d\nu_x(z).
\end{aligned}
\]
Applying the preceding identity to $\phi$ on $\quot{G}$ and
$h\mapsto\phi(hg_0)$ on $\quot{\Hx}$ gives
\begin{equation}\label{eq:disint}
\begin{aligned}
  \int_{\mathcal C_G} A_\phi(c')\,dc'
    &=\int_{\quot{G}}\phi(g)\,dg,\\
  \int_{\mathcal C_x} B_{\phi,g_0}(c)\,dc
    &=\int_{\quot{\Hx}}\phi(hg_0)\,dh.
\end{aligned}
\end{equation}

For $c=\bar h\in\mathcal C_x$, the class of $hg_0$ in
$\mathcal C_G$ is $p_x(c)\bar g_0$. Proposition~\ref{prop:translated-spin}
thus gives
\[
  \bigl|B_{\phi,g_0}(c)-A_\phi(p_x(c)\bar g_0)\bigr|
  \ll \cpl(Fx)^{-\delta}\Sob(\phi)
\]
uniformly in $c$. The map $c\mapsto p_x(c)\bar g_0$ sends
Haar probability on $\mathcal C_x$ to Haar probability on
$\mathcal C_G$ by surjectivity of $p_x$ and translation invariance.
Integrating the bound over $\mathcal C_x$ and applying
\eqref{eq:disint} proves Theorem~\ref{thm:equi} with
$\delta=1/A_3$.
\qed

\begin{remark}\label{rem:spinpieces}
Both component groups are infinite. At almost every finite place
the construction in Lemma~\ref{lem:spinor}\ref{sp:b} realizes either
unit square class integrally in $\Hx(F_v)$. Independent choices give
uncountably many spinor norm tuples, whereas $J(F)$ has countable
image. Uniformity in $h$ in Proposition~\ref{prop:translated-spin}
preserves the exponent of \cite[Corollary~2.3]{ELMW25} under averaging.
\end{remark}

\section{The local restriction measure}\label{sec:local}

In this section we study the restriction of a
spherical matrix coefficient from an orthogonal
group to the stabilizer of a nonisotropic vector.
The resulting positive-definite function determines
a probability measure on the spherical unitary
dual of the stabilizer. Under a strict bound on the
ambient Satake exponent we prove that the restriction
measure is equivalent to spherical Plancherel measure,
with support equal to the whole tempered spherical dual.
We also give its density in terms of local $L$-factors.

Let $k$ be a finite extension of $\mathbb Q_p$
for an odd prime $p$, with ring of integers
$\mathfrak o$, uniformizer $\varpi$ and residue
cardinality $q$.
Let $L$ be a unimodular quadratic $\mathfrak o$-lattice
of rank $d\geq5$, and suppose that
$V=L\otimes_{\mathfrak o}k$ has maximal Witt index
$r=\lfloor d/2\rfloor$.

Fix a unit vector $x\in L$.
By Lemma~\ref{lem:goodplace}, we have an orthogonal
decomposition
\[
  L=\mathfrak ox\perp M,
  \qquad M=x^\perp\cap L,
\]
where $M$ is unimodular. Put
\[
\begin{aligned}
  G&=\SO(V), & K&=\SO(L),\\
  H&=\SO(M\otimes_{\mathfrak o}k),
  & K_H&=\SO(M)=H\cap K.
\end{aligned}
\]
We regard $H$ as a subgroup of $G$ by extending
its elements trivially on $kx$.

The group $G$ is split, and $K$ and $K_H$ are
hyperspecial subgroups.
If $d=2r$, then $H$ is split of type $B_{r-1}$.
If $d=2r+1$, then $H$ is either split of type
$D_r$ or its non-split unramified quasi-split
form; cf.\ Lemma~\ref{lem:complement}.

We normalize the Haar measures on $G$ and $H$ by
\[
  \vol(K)=\vol(K_H)=1.
\]
At a good place $v$ we take $k=F_v$ and use
the local model $(H_v,K_{H,v})$ attached to
$\varepsilon_v$.

\subsection{Statement}\label{ss:local-statement}

Let $\widehat H^{\mathrm{sph}}$ denote the unitary
$K_H$-spherical dual of $H$.
We identify its elements with their normalized
positive-definite zonal spherical functions
$\omega$ and equip it with the topology of uniform
convergence on compact subsets of $H$.
With this topology it is compact. Indeed, since $K_H$ is
open, uniform convergence on compact subsets is equivalent
to pointwise convergence on the discrete double-coset space
$K_H\backslash H/K_H$. Normalized positive-definite spherical
functions are bounded in absolute value by one, and
normalization, positive-definiteness and the spherical
functional equation
$\int_{K_H}\omega(ykz)\,dk=\omega(y)\omega(z)$
are preserved under pointwise limits. Thus the spherical dual
is a closed subset of a product of closed unit discs, which is
compact by Tychonoff's theorem.

In this section we use the full spherical Hecke
algebra
\[
  \Hecke(H)=C_c^\infty(K_H\backslash H/K_H),
\]
including when $H$ is even orthogonal.
Its transforms separate points of the full spherical
unitary dual, as required in our application of
Stone--Weierstrass in \S\ref{ss:local-proof}.
We pass to the standard parameter space of
\S\ref{ss:satake} only after establishing the
local theorem.

For $h\in\Hecke(H)$, we define its spherical
transform by
\[
  \widehat h(\omega)=\int_Hh(y)\omega(y)\,dy.
\]
This is the scalar by which $h$ acts on the
$K_H$-fixed line of the representation
associated with $\omega$.

Let $\nu_H$ be the spherical Plancherel measure.
With our normalization of Haar measure, it is
a probability measure characterized by the
inversion identity
\[
  h(1)=
  \int_{\widehat H^{\mathrm{sph}}}
    \widehat h(\omega)\,d\nu_H(\omega)
  \qquad(h\in\Hecke(H)).
\]
Indeed, this is the Bochner--Godement measure
of $\mathbf 1_{K_H}$, since
\[
  \langle\lambda_H(y)\mathbf 1_{K_H},
    \mathbf 1_{K_H}\rangle
  =\vol(yK_H\cap K_H)
  =\mathbf 1_{K_H}(y),
\]
where $\lambda_H$ is the left regular representation.
Pairing this identity with $h\in\Hecke(H)$ gives
the inversion formula, since
$\int_{K_H}h(y)\,dy=h(1)$.
By the spherical Plancherel formula
\cite[Lemma~3.2 and \S3.3]{ST16}, $\nu_H$ is concentrated
on the spherical representations with unitary Satake
parameters, that is, on $\widehat H^{\mathrm{sph}}_{\mathrm{temp}}$.

Now let $\pi$ be an irreducible unitary
$K$-spherical representation of $G$, let $e$
be a unit vector in $\pi^K$, and write
\[
  \Xi_\pi(g)=\langle\pi(g)e,e\rangle.
\]
The restricted function $\Xi_\pi|_H$ is
positive-definite, bi-$K_H$-invariant and
normalized to take the value one at the identity.
By the Bochner--Godement theorem for the Gelfand
pair $(H,K_H)$ \cite[Theorem~9.3.4]{Wolf07},
there is a unique probability measure $\mu_\pi$
on $\widehat H^{\mathrm{sph}}$ satisfying
\begin{equation}\label{eq:mu-def}
  \Xi_\pi(y)=
  \int_{\widehat H^{\mathrm{sph}}}
    \omega(y)\,d\mu_\pi(\omega)
  \qquad(y\in H).
\end{equation}
Equivalently, for every $h\in\Hecke(H)$,
\begin{equation}\label{eq:mu-hecke}
\begin{aligned}
  \langle\pi(h)e,e\rangle
  &=\int_Hh(y)\Xi_\pi(y)\,dy\\
  &=\int_{\widehat H^{\mathrm{sph}}}
      \widehat h(\omega)\,d\mu_\pi(\omega).
\end{aligned}
\end{equation}

We call $\mu_\pi$ the \emph{restriction measure}
of $\pi$. It is the spectral measure of the
spherical vector $e$ for the action of the
spherical Hecke algebra of $H$.
In Section~\ref{sec:selection}, these restriction
measures will appear as the local factors of the
limiting period-weighted spectral distribution.

For a unitary spherical $\pi$, the construction of $\mu_\pi$
uses only the unimodularity of $L$ and the condition
$Q(x)\in\mathfrak o^\times$. It requires no bound on $\expo(\pi)$.
We use the maximal Witt index assumption in the Cartan
calculation below.
Our main local result shows that the strict
inequality $\expo(\pi)<\tfrac12$, with $\expo$
defined in \eqref{eq:exponent}, forces absolute
continuity with respect to spherical Plancherel
measure.

\begin{theorem}\label{thm:local}
Let $\pi$ be an irreducible unitary $K$-spherical
representation of $G$ with $\expo(\pi)<\tfrac12$.
Then $\Xi_\pi|_H$ belongs to $L^2(H)$.

Moreover, the restriction measure $\mu_\pi$ is
absolutely continuous with respect to the spherical
Plancherel measure $\nu_H$, and its Radon--Nikodym
derivative satisfies
\[
  \frac{d\mu_\pi}{d\nu_H}\in L^2(\nu_H),
\]
with
\[
  \left\lVert
    \frac{d\mu_\pi}{d\nu_H}
  \right\rVert_{L^2(\nu_H)}
  =
  \left\lVert\Xi_\pi|_H\right\rVert_{L^2(H)}.
\]
In particular,
\[
  \mu_\pi
  \bigl(\widehat H^{\mathrm{sph}}_{\mathrm{temp}}\bigr)
  =1.
\]
\end{theorem}

Some restriction on the Satake exponent is necessary.
For the trivial representation of $G$ we have $\Xi_\pi|_H=1$,
so uniqueness in \eqref{eq:mu-def} gives
$\mu_\pi=\delta_{\mathbf 1_H}$, the point mass at the trivial
representation of $H$, which is not tempered.

For tempered $\pi$, compare the estimates for local
Gross--Prasad periods in
\cite[proof of Proposition~1.1, \S4]{II10}.
Theorem~\ref{thm:local} gives tempered support even
when $0<\expo(\pi)<\tfrac12$.

Let
\[
  s_H:\widehat H^{\mathrm{sph}}\longrightarrow\sphdual{H}
\]
be the standard Satake parameter map of
\S\ref{ss:satake}.
For odd orthogonal groups this is an identification,
while for even orthogonal groups it is the quotient
by the orthogonal outer action.

We use the same symbol $\mu_\pi$ for the push-forward of
the restriction measure when working on $\sphdual{H}$.

For $\pi=\Pi_v$ and $(H,K_H)=(H_v,K_{H,v})$,
the resulting probability measure on $\sphdual{v}$
is the measure
$\mu_v=\mu_{\Pi_v,\varepsilon_v}$ of
\S\ref{ss:method}.

\begin{corollary}\label{cor:local}
Suppose that $V$ satisfies \ref{H1} and \ref{H2},
and let $\Pi$ be an automorphic representation of
$G=\SO(V)$ with generic global Arthur parameter,
as in \S\ref{ss:main}.
Let $v$ be a good place and fix a unit class
$\varepsilon_v$.
Then $\mu_v=\mu_{\Pi_v,\varepsilon_v}$ has no atoms and
\[
  \supp\mu_v=\sphdual{v}^{\mathrm{temp}},
  \qquad
  \mu_v(\sphdual{v}^{\mathrm{temp},*})=1.
\]
\end{corollary}

\begin{proof}
By Lemma~\ref{lem:LRS}, $\expo(\Pi_v)<\tfrac12$.
Proposition~\ref{prop:full-support} below gives full tempered
support on the spherical dual, hence also on its continuous
image under $s_{H_v}$. By \cite[Lemma~3.2 and Proposition~3.3]{ST16},
spherical Plancherel measure comes from a measure absolutely
continuous with respect to Haar measure on the compact parameter
torus. This torus has positive dimension even for the non-split
stabilizer when $d=5$. Its map to $\sphdual{v}^{\mathrm{temp}}$
has finite fibres, and the parameters with a repeated eigenvalue
have Haar-null preimage by Lemma~\ref{lem:open-temp}. Thus
absolute continuity in Theorem~\ref{thm:local} already gives
both the assertion about atoms and the mass formula.
\end{proof}

We first construct compatible Cartan decompositions
of $G$ and $H$ and establish the identity
\[
  \langle\rho_G,\tilde\lambda\rangle
  -\langle\rho_H,\lambda\rangle
  =\tfrac12\lVert\lambda\rVert_1,
\]
where the relative roots are counted with multiplicity.

Combining this identity with a bound for the
spherical functions of $G$ yields square-integrability
of $\Xi_\pi|_H$ under the hypothesis
$\expo(\pi)<\tfrac12$.
Finally, the spherical Plancherel theorem and
uniqueness of the restriction measure give absolute
continuity and the asserted norm identity. In
\S\ref{ss:density} we use the remaining decay to prove
full support and then evaluate the density.

\subsection{Compatible Cartan decompositions}
\label{ss:cartan}

Put $W=x^\perp$. Recall that $r=\lfloor d/2\rfloor$ is the
Witt index of $V$, and let $s=r_H$ be the Witt index of $W$.
We choose integral hyperbolic planes
$P_i=\mathfrak oe_i\oplus\mathfrak of_i$, with
$\langle e_i,f_i\rangle=1$, so that
\[
  M=P_1\perp\cdots\perp P_s\perp M_0,\qquad
  L=P_1\perp\cdots\perp P_r\perp L_0,
\]
where $M_0$ and $L_0$ are anisotropic over $k$.

Indeed, whenever the generic fibre of a unimodular
lattice is isotropic, scale an isotropic vector to a
primitive vector $e$. By unimodularity there exists
$f$ in the lattice with $\langle e,f\rangle=1$.
Replacing $f$ by $f-Q(f)e$ makes it isotropic
without changing this pairing. The resulting
hyperbolic plane is unimodular and hence splits off
orthogonally, leaving a unimodular complement.

Apply this procedure first to $M$. Since
$L=M\perp\mathfrak ox$, the remaining lattice
$M_0\perp\mathfrak ox$ is unimodular and its generic
fibre has Witt index $r-s$. As $r-1\leq s\leq r$,
the same procedure splits off at most one further
hyperbolic plane.

For $J=G,H$, let $A_J$ be the maximal split torus
acting on the corresponding planes by
$e_i\mapsto t_i e_i$, $f_i\mapsto t_i^{-1}f_i$,
and trivially on the remaining summand.
Write $\epsilon_i$ for the coordinate characters,
$\varpi^\lambda=\lambda(\varpi)$ and
$\|\lambda\|_1=\sum_i|\lambda_i|$.
In these coordinates $X_*(A_H)\hookrightarrow X_*(A_G)$
is the identity if $s=r$ and appends a zero otherwise.

Use the usual dominant chambers for relative types
$B_t$ and $D_t$, respectively
\[
  \lambda_1\geq\cdots\geq\lambda_t\geq0,\qquad
  \lambda_1\geq\cdots\geq\lambda_{t-1}\geq|\lambda_t|.
\]
The non-split even stabilizer has relative type $B_{r-1}$.
For dominant $\lambda$ of $H$, the $G$-dominant
representative of its image is
\begin{equation}\label{eq:tilde}
  \tilde\lambda=
  \begin{cases}
    (\lambda_1,\ldots,\lambda_{r-1},|\lambda_r|),&s=r,\\
    (\lambda_1,\ldots,\lambda_{r-1},0),&s=r-1.
  \end{cases}
\end{equation}
Indeed, when $s=r$, the passage from type $D_r$ to
type $B_r$ allows an independent sign change in the
last coordinate. When $s=r-1$, the image of $\lambda$
is already dominant.
In particular $\|\tilde\lambda\|_1=\|\lambda\|_1$.
Write $\rho_J$ for the half-sum of the positive
relative roots of $J$, counted with multiplicity.

\begin{lemma}\label{lem:cartan}
With the notation above, let $X_*(A_H)^+$ denote
the set of dominant cocharacters of $A_H$.
\begin{enumerate}[label=\textup{(\alph*)}]
\item\label{cartan:a}
The Cartan decomposition of $H$ is
\[
  H=\bigsqcup_{\lambda\in X_*(A_H)^+}
       K_H\varpi^\lambda K_H.
\]
There exists a constant $C_H>0$, independent of
$\lambda$, such that
\[
  \vol(K_H\varpi^\lambda K_H)
  \leq C_H q^{2\langle\rho_H,\lambda\rangle}.
\]

\item\label{cartan:b}
For every $\lambda\in X_*(A_H)^+$, we have
\[
  \varpi^\lambda\in K\varpi^{\tilde\lambda}K.
\]

\item\label{cartan:c}
For every $\lambda\in X_*(A_H)^+$, we have
\[
  \langle\rho_G,\tilde\lambda\rangle
  -\langle\rho_H,\lambda\rangle
  =\tfrac12\lVert\lambda\rVert_1.
\]
\end{enumerate}
\end{lemma}

\begin{proof}
\ref{cartan:a}
The integral hyperbolic decompositions constructed
above show that $A_G$ and $A_H$ extend to split
tori in the reductive group schemes $\SO(L)$ and
$\SO(M)$, respectively.
These tori are maximal split in both the generic
and special fibres.
Consequently, the hyperspecial vertices corresponding
to $K$ and $K_H$ lie in the apartments of $A_G$
and $A_H$, respectively.

In the Cartan decomposition \cite[p.~392, (20)]{Cas80},
the centralizer of $A_H$ is the product of $A_H$ with
$\SO(M_0\otimes_{\mathfrak o} k)$. The latter is trivial
or a compact unramified norm-one torus contained in $K_H$.
Thus the dominant representatives are precisely
$\varpi^\lambda$ as above. They are distinct since the
Cartan parameter is unique modulo the relative Weyl group.
To bound the volume,
put $a=\varpi^\lambda$ and choose the Iwahori
subgroup $I\subset K_H$ corresponding to the
positive roots. Write $T=Z_H(A_H)$ and let
$U^\pm$ be the opposite unipotent radicals.
By Iwahori factorization \cite[p.~393, (23)]{Cas80},
\[
  I=U_I^+ T_I U_I^-,
  \qquad U_I^\pm=I\cap U^\pm,\quad T_I=I\cap T.
\]
Dominance gives $aU_I^+a^{-1}\subseteq U_I^+$
and $a^{-1}U_I^-a\subseteq U_I^-$.
Thus $I\cap aIa^{-1}$ contains $T_I U_I^-$,
so each coset has a representative in $U_I^+$.
Since $a$ normalizes $U^+$, we have
$U_I^+\cap aIa^{-1}=aU_I^+a^{-1}$. It follows that
\[
\begin{aligned}
  [I:I\cap aIa^{-1}]
  &=[U_I^+:aU_I^+a^{-1}]\\
  &=\left|\det(\operatorname{Ad}(a)
        \mid\operatorname{Lie} U^+)\right|_k^{-1}
   =q^{2\langle\rho_H,\lambda\rangle}.
\end{aligned}
\]
Here each relative root contributes with its
multiplicity. Our normalization of Haar measure gives
\[
  \vol(K_HaK_H)
  =[K_H:K_H\cap aK_Ha^{-1}]
  \leq [K_H:I]\,q^{2\langle\rho_H,\lambda\rangle}.
\]

\ref{cartan:b}
If $s=r-1$, the image of $\lambda$ is already dominant.
If $s=r$, then $d=2r+1$ and $H$ is split.
The isometry interchanging $e_r$ and $f_r$, sending
$x$ to $-x$ and fixing the other planes lies in $K$.
It realizes the last sign change in \eqref{eq:tilde}.

\ref{cartan:c}
For a cocharacter $\eta$ of $A_J$, let $p_E(\eta)$ be
the sum of its positive weights on a $J$-module $E$,
with multiplicity. Thus for dominant $\eta$ we have
$p_{\operatorname{Lie}J}(\eta)=2\langle\rho_J,\eta\rangle$.
As $H$-modules we have
\[
  \operatorname{Lie}G\simeq\bigwedge\nolimits^2 V
  \simeq \operatorname{Lie}H\oplus W,
\]
since $V=W\perp kx$ and $H$ fixes $x$.
The image of $\lambda$ and $\tilde\lambda$ are Weyl
conjugate in $G$. Hence
\[
\begin{aligned}
  2\langle\rho_G,\tilde\lambda\rangle
  -2\langle\rho_H,\lambda\rangle
  &= p_{\operatorname{Lie}G}(\lambda)
     -p_{\operatorname{Lie}H}(\lambda)\\
  &=p_W(\lambda)=\sum_{i=1}^s|\lambda_i|.
\end{aligned}
\]
Indeed, the weights of $\lambda$ on $W$ are the pairs
$\lambda_i,-\lambda_i$ and zeros on $M_0\otimes_{\mathfrak o} k$.
The same computation counts the relative root multiplicities
when $H$ is non-split.
\end{proof}

\subsection{A bound for spherical functions}\label{ss:sphbound}

For $J=G,H$, put $K_G=K$, let $m$ be the split rank of $J$
and write $E$ for its defining space. Parametrize unramified
characters of $Z_J(A_J)$ by $z\in(\C^\times)^m$, with
$\chi_z(\varpi^\nu)=z^\nu=\prod_i z_i^{\nu_i}$. The anisotropic
factor of the centralizer lies in $K_J$. Write $\omega_{J,z}$
for the normalized spherical function of the corresponding
normalized principal series and put
\[
  t(z)=\max_i\bigl|\log_q|z_i|\bigr|.
\]
For the inducing parameter of $\pi$ this gives
$\omega_{G,z}=\Xi_\pi$ and $t(z)=\expo(\pi)$.

\begin{lemma}\label{lem:sphbound}
For fixed $y\in J$, $\omega_{J,z}(y)$ is a Laurent polynomial
in $z$. For every $\epsilon>0$ and every dominant $\mu$ we have
\[
  |\omega_{J,z}(\varpi^\mu)|
  \ll_{J,\epsilon}
  q^{-\langle\rho_J,\mu\rangle+(t(z)+\epsilon)\|\mu\|_1}
\]
uniformly in $z$ and $\mu$.
\end{lemma}

\begin{proof}
For the unipotent radical $N$ of the chosen minimal parabolic,
the spherical integral formula \cite[\S5]{II10} gives
\[
  \omega_{J,z}(y)=\int_{K_J}\phi_z(ky)\,dk,\qquad
  \phi_z(n\varpi^\nu k')=z^\nu q^{-\langle\rho_J,\nu\rangle}
  \quad(n\in N,\ k'\in K_J).
\]
Only finitely many Iwasawa projections $\nu$ occur for fixed $y$,
which proves the polynomial assertion.

If $k_1\varpi^\mu=n\varpi^\nu k_2$ with $k_i\in K_J$, equip
$\bigwedge^m E$ with the norm from the exterior power of the
lattice $L$ or $M$. In a basis adapted to the isotropic flag,
$n\varpi^\nu$ has eigenvalues $\varpi^{\pm\nu_i}$ and ones
on the remaining block. This also holds for the two-dimensional
anisotropic block in the non-split case, since the compact torus
factor has been absorbed into $k_2$. Bounding the spectral radius
by the operator norm gives
\[
  q^{\|\nu\|_1}
  \leq\left\|\bigwedge^m(n\varpi^\nu)\right\|_{\mathrm{op}}
  =\left\|\bigwedge^m\varpi^\mu\right\|_{\mathrm{op}}
  =q^{\|\mu\|_1}.
\]
Here $K_J$ acts isometrically and the torus acts diagonally in
the integral basis of \S\ref{ss:cartan}. Thus
$|z^\nu|\leq q^{t(z)\|\mu\|_1}$, and integration gives
\[
  |\omega_{J,z}(\varpi^\mu)|
    \leq q^{t(z)\|\mu\|_1}\omega_{J,\mathbf 1}(\varpi^\mu),
\]
where $\mathbf 1$ denotes the trivial inducing character.

To bound the last spherical function, choose a regular real
linear form $\xi$ on the cocharacter space. The spherical
function at $\varpi^\mu$ for the character
$\varpi^\nu\mapsto q^{u\langle\xi,\nu\rangle}$ is entire in
$u$. Choose $c>0$ so small that the character is regular for
$0<|u|\leq c$ and $c\max_w\|w\xi\|_\infty<\epsilon$, with $w$
in the relative Weyl group. On $|u|=c$ the coefficients in the
spherical function formula \cite[Theorems~3.1 and~4.2]{Cas80}
are bounded independently of $\mu$, and the Weyl translates of
the character have modulus at most $q^{\epsilon\|\mu\|_1}$ at
$\varpi^\mu$. Including the modular factor and applying the
maximum modulus principle at $u=0$ gives
\[
  \omega_{J,\mathbf 1}(\varpi^\mu)
  \ll_{J,\epsilon}q^{-\langle\rho_J,\mu\rangle+\epsilon\|\mu\|_1}.
  \qedhere
\]
\end{proof}

\subsection{Square-integrability}\label{ss:L2}

\begin{proposition}\label{prop:L2}
Let $\pi$ be an irreducible unitary $K$-spherical
representation of $G$ with $\expo(\pi)<\tfrac12$.
Then $\Xi_\pi|_H\in L^2(H)$.
\end{proposition}

\begin{proof}
Choose $\expo(\pi)<\theta<\tfrac12$ and put $a=1-2\theta>0$.
Apply Lemma~\ref{lem:sphbound} to $G$ with
$\epsilon=\theta-\expo(\pi)$ and denote its constant by $C$.
For $\lambda\in X_*(A_H)^+$, the function $\Xi_\pi$ takes the
constant value $\Xi_\pi(\varpi^{\tilde\lambda})$ on
$K_H\varpi^\lambda K_H$ by Lemma~\ref{lem:cartan}\ref{cartan:b}.
By Lemmas~\ref{lem:cartan}\ref{cartan:a} and~\ref{lem:sphbound},
the contribution of this double coset to the squared $L^2$-norm
is at most
\[
  C_H C^2 q^{2\langle\rho_H,\lambda\rangle
          -2\langle\rho_G,\tilde\lambda\rangle
          +2\theta\lVert\tilde\lambda\rVert_1}
  = C_H C^2 q^{-a\lVert\lambda\rVert_1}.
\]
Here we used Lemma~\ref{lem:cartan}\ref{cartan:c} and
$\lVert\tilde\lambda\rVert_1=\lVert\lambda\rVert_1$.
Summing over the Cartan decomposition and enlarging the sum
to $\Z^s$ gives
\[
  \int_H|\Xi_\pi(y)|^2\,dy
  \leq C_H C^2\left(\sum_{n\in\Z}q^{-a|n|}\right)^s<\infty.
  \qedhere
\]
\end{proof}

\subsection{Proof of Theorem~\ref{thm:local}}
\label{ss:local-proof}

By Proposition~\ref{prop:L2}, $\varphi=\Xi_\pi|_H$ belongs to
$L^2(K_H\backslash H/K_H)$. Inversion at the identity applied to
$h^*\ast h$ gives $\|\widehat h\|_{L^2(\nu_H)}=\|h\|_{L^2(H)}$.
The transforms form a unital self-adjoint algebra and separate
points, since the transform of $\mathbf 1_{K_HyK_H}$ at $\omega$
is $\vol(K_HyK_H)\omega(y)$. By Stone--Weierstrass they are
uniformly dense in $C(\widehat H^{\mathrm{sph}})$, hence dense
in $L^2(\nu_H)$. Thus the spherical transform extends to a
unitary operator
\[
  \mathcal F_H:L^2(K_H\backslash H/K_H)
  \xrightarrow{\sim} L^2(\widehat H^{\mathrm{sph}},\nu_H).
\]

Put $\Phi=\overline{\mathcal F_H(\overline\varphi)}$, with
the transform taken in $L^2$. Since $\nu_H$ is a probability
measure, $\Phi\in L^1(\nu_H)$ as well, so $\Phi\,\nu_H$ is a
finite complex measure. For every $h\in\Hecke(H)$,
\eqref{eq:mu-hecke} and Plancherel give
\begin{equation}\label{eq:plancherel-pairing}
  \int\widehat h\,d\mu_\pi
  =\int_H h(y)\varphi(y)\,dy
  =\langle\widehat h,\mathcal F_H(\overline\varphi)\rangle_{L^2(\nu_H)}
  =\int\widehat h\,\Phi\,d\nu_H.
\end{equation}

By uniform density, \eqref{eq:plancherel-pairing} identifies the two finite
measures, giving $\mu_\pi=\Phi\,\nu_H$.

As $\mu_\pi$ is a probability measure, $\Phi$ is nonnegative
almost everywhere and has integral one. Unitarity gives
\[
  \left\lVert\frac{d\mu_\pi}{d\nu_H}\right\rVert_{L^2(\nu_H)}
  =\lVert\Phi\rVert_{L^2(\nu_H)}
  =\lVert\overline\varphi\rVert_{L^2(H)}
  =\lVert\Xi_\pi|_H\rVert_{L^2(H)}.
\]
Since $\nu_H$ is concentrated on the tempered spherical dual,
absolute continuity gives
$\mu_\pi(\widehat H^{\mathrm{sph}}_{\mathrm{temp}})=1$.
\qed

\subsection{Full support and the local density}\label{ss:density}

\begin{proposition}\label{prop:full-support}
Under the hypotheses of Theorem~\ref{thm:local}, the measures
$\mu_\pi$ and $\nu_H$ are equivalent and their common support
is $\widehat H^{\mathrm{sph}}_{\mathrm{temp}}$. On this dual a
continuous representative of the density is
\begin{equation}\label{eq:local-period}
  I_\pi(\sigma)=\int_H\Xi_\pi(y)\overline{\omega_\sigma(y)}\,dy,
  \qquad d\mu_\pi=I_\pi\,d\nu_H,
\end{equation}
where $\omega_\sigma$ is the normalized spherical function of
$\sigma$. The integral converges absolutely and the pullback of
$I_\pi$ to the compact parameter torus is real analytic.
\end{proposition}

\begin{proof}
Let $T_u=(S^1)^s$ be the compact torus of unitary inducing
parameters for $H$. By \cite[Lemma~3.2 and Proposition~3.3]{ST16},
its quotient by the relative Weyl group parametrizes the tempered
spherical dual. The Plancherel density on $T_u$ with respect to
Haar measure is real analytic. Indeed, the denominator in the
determinant formula there is nonzero since the adjoint eigenvalues
have modulus one and $q^{-1}<1$. The density has integral one,
so its zero set is Haar-null on the connected torus. Thus $\nu_H$
has full tempered support.

Choose $\eta,\epsilon>0$ with
$\expo(\pi)+\eta+2\epsilon<\tfrac12$. For $t(z)<\eta$ consider
\[
  F(z)=\int_H\Xi_\pi(y)\,\omega_{H,z}(y^{-1})\,dy.
\]
For $z\in T_u$ we have
$\omega_{H,z}(y^{-1})=\overline{\omega_{H,z}(y)}$ by unitarity.
Using $y^{-1}$ keeps the integrand holomorphic in $z$.
Put $C_\lambda=K_H\varpi^\lambda K_H$. If $w_0$ is the longest
relative Weyl element, then $C_\lambda^{-1}=C_{-w_0\lambda}$.
The signed permutation $-w_0$ preserves the $\ell^1$-norm,
and $w_0\rho_H=-\rho_H$ gives
$\langle\rho_H,-w_0\lambda\rangle=\langle\rho_H,\lambda\rangle$.
By Lemmas~\ref{lem:cartan} and~\ref{lem:sphbound},
\[
\begin{aligned}
  \int_{C_\lambda}|\Xi_\pi(y)\omega_{H,z}(y^{-1})|\,dy
  &\ll q^{\langle\rho_H,\lambda\rangle
            -\langle\rho_G,\tilde\lambda\rangle
            +(\expo(\pi)+\eta+2\epsilon)\|\lambda\|_1}\\
  &=q^{-(1/2-\expo(\pi)-\eta-2\epsilon)\|\lambda\|_1}.
\end{aligned}
\]
This bound is summable independently of $z$. Each double coset
contributes a Laurent polynomial, so $F$ is holomorphic on this
neighbourhood of $T_u$. Its restriction descends to the continuous
function $I_\pi$ in \eqref{eq:local-period}.

We now identify this pointwise integral with the
$L^2$-density constructed in \S\ref{ss:local-proof}.
Truncate $\varphi=\Xi_\pi|_H$ to $\|\lambda\|_1\leq n$.
The corresponding integrals converge uniformly on the tempered
dual to $I_\pi$. By Plancherel they also converge in $L^2(\nu_H)$
to $\Phi=\overline{\mathcal F_H(\overline\varphi)}$.
Thus $I_\pi=\Phi$ almost everywhere.
Since $\Phi\geq0$ almost everywhere and $\nu_H$ has full tempered
support, continuity gives $I_\pi\geq0$ everywhere on this dual.
It has integral one, so its real-analytic pullback to $T_u$
is not identically zero. Its zero set is therefore Haar-null,
hence $\nu_H$-null after passage to the quotient. This proves
equivalence and the support assertion.
\end{proof}

\begin{remark}[Euler factors]\label{rem:euler}
The unramified calculation of Ichino and Ikeda
\cite[Theorem~1.2 and \S5]{II10} gives, for every tempered
spherical $\sigma$,
\begin{equation}\label{eq:euler-density}
  I_\pi(\sigma)=
  \Delta_G\,
  \frac{L(\tfrac12,\pi\times\sigma)}
       {L(1,\pi,\mathrm{Ad})L(1,\sigma,\mathrm{Ad})},
\end{equation}
where, with $\zeta_k(u)=(1-q^{-u})^{-1}$,
\[
  \Delta_G=
  \begin{cases}
    \prod_{j=1}^r\zeta_k(2j),&d=2r+1,\\
    \zeta_k(r)\prod_{j=1}^{r-1}\zeta_k(2j),&d=2r.
  \end{cases}
\]
The factor is $\Delta_{G_1,v}$ of \cite[\S1]{II10}, with
$G_1=G$ and $G_0=H$. In even ambient dimension the discriminant
character $\chi$ of $G$ is trivial because $G$ is split, so
$L_k(r,\chi)=\zeta_k(r)$. In odd ambient dimension $\Delta_G$
is independent of the discriminant of $H$. Ichino and Ikeda
treat the quasi-split non-split even stabilizer explicitly in
\cite[\S5, Case~A, pp.~1392--1393]{II10}.

Both groups and representations are unramified, $K_H\subset K$,
the hyperspecial subgroups have volume one and the spherical
vectors have norm one. Thus \textup{(U1)--(U6)} of \cite[\S1]{II10}
hold. Their normalized integral is one, whereas $I_\pi$ in
\eqref{eq:local-period} is the unnormalized local Gross--Prasad
integral. Taking the contragredient on the $H$-side leaves the
standard eigenvalue multiset unchanged.

The calculation in \cite[\S5]{II10} at unitary inducing characters
suffices for the whole range $\expo(\pi)<1/2$.
Write the inducing coordinates of $\pi$ as $u_iq^{a_i}$,
with $|u_i|=1$ and $a_i\in\R$, and put
\[
  z(w)=(u_iq^{wa_i})_i,\qquad
  \mathcal D=\{w\in\C:|\operatorname{Re}w|\expo(\pi)<1/2\}.
\]
Then $t(z(w))=|\operatorname{Re}w|\expo(\pi)$.
For fixed tempered spherical $\sigma$, consider
\[
  J(w)=\int_H\omega_{G,z(w)}(y)
                  \overline{\omega_\sigma(y)}\,dy.
\]
On a compact subset $C\subset\mathcal D$ choose $\epsilon>0$
with $b=\max_{w\in C}t(z(w))+2\epsilon<1/2$. The estimate in
the proof of Proposition~\ref{prop:full-support}, now varying
the $G$-factor, bounds the absolute integral over $C_\lambda$
by $O_C(q^{-(1/2-b)\|\lambda\|_1})$. Each term of the Cartan
sum is entire in $w$ by Lemma~\ref{lem:sphbound}, so locally
uniform convergence gives holomorphy of $J$ on $\mathcal D$.
This uses no irreducibility of the intermediate principal series.
The Euler quotient in \eqref{eq:euler-density} at the deformed
parameter is holomorphic there by the bounds below. For $w\in i\R$
the inducing characters are unitary, so the two functions agree
by \cite[Theorem~1.2 and \S5]{II10}. The identity theorem gives
equality throughout $\mathcal D$, in particular at $w=1$,
where $J(1)=I_\pi(\sigma)$.

To check the Euler factors, put $A=S(\pi)$ and $B=S(\sigma)$. On the dual group
the adjoint representation is the symmetric square of the
standard representation for odd orthogonal groups and the
exterior square for even orthogonal groups. The latter identification
$\mathfrak{so}_{2m}\simeq\bigwedge^2\C^{2m}$ is equivariant under
$\Or_{2m}(\C)$, so it includes the non-split Frobenius coset.
In particular, when $H$ is non-split, write
$B=\{b_1,\dots,b_{2r-2},1,-1\}$. Then
\[
  L(1,\sigma,\mathrm{Ad})^{-1}
  =(1+q^{-1})\prod_i(1-q^{-2}b_i^2)
                 \prod_{i<j}(1-q^{-1}b_ib_j).
\]
The two fixed eigenvalues contribute
$\prod_{\alpha\in A}(1-q^{-1}\alpha^2)^{-1}$ to the tensor
factor, cancelling the diagonal terms of the ambient symmetric
square in \eqref{eq:euler-density}.

For $\alpha,\alpha'\in A$ and $\beta,\beta'\in B$ we have
\[
  q^{-1/2}|\alpha\beta|\leq q^{\expo(\pi)-1/2}<1,\quad
  q^{-1}|\alpha\alpha'|\leq q^{2\expo(\pi)-1}<1,\quad
  q^{-1}|\beta\beta'|=q^{-1}<1.
\]
The same bounds hold on $\mathcal D$ with $\expo(\pi)$ replaced by
$|\operatorname{Re}w|\expo(\pi)$. Thus the density never vanishes
and, by Proposition~\ref{prop:full-support} and compactness,
$0<c_\pi\leq I_\pi\leq C_\pi<\infty$ on the tempered dual.
Since the expression depends only on $B$ for fixed $\pi$, it
also gives the density after pushing both measures forward by
$s_H$. The proof of full support is independent of this evaluation.
\end{remark}

\begin{remark}\label{rem:unit-types}
Suppose first that $d=2r$.
The two unit classes $\varepsilon$ give split
odd orthogonal stabilizers, with isomorphic
hyperspecial pairs $(H,K_H)$.
Choose an identification of these pairs
preserving the Cartan coordinates.

For each dominant cocharacter $\lambda$,
Lemma~\ref{lem:cartan}\ref{cartan:b} gives the same
value on the corresponding double coset in both models, namely
\[
  \Xi_\pi(\varpi^{(\lambda,0)}).
\]
Thus the two restricted spherical functions
coincide under the chosen identification.
By uniqueness of the spherical restriction
measure in \eqref{eq:mu-def}, the two measures
associated with a given $\pi$ also coincide.

This equality concerns the restriction measures
and does not require conjugacy of the two
stabilizers inside $G$.

If $d=2r+1$, the two unit classes instead give
the split and the non-split unramified forms
of the even orthogonal stabilizer.
The corresponding restriction measures live
on different spherical parameter spaces.
\end{remark}

\section{Period-weighted spectral distribution and generic summands}
\label{sec:selection}

We return to the global setting of \S\ref{ss:main}.
Thus $V$ satisfies \ref{H1} and \ref{H2}, and
$\Pi\subset L^2(\quot{G})$ is a fixed irreducible
automorphic realization with generic global Arthur
parameter.
We fix a nonzero smooth vector $f\in\Pi$,
an $\cO$-lattice $L\subset V$, a finite set $R$
of good places, and a choice of unit classes
$\varepsilon=(\varepsilon_v)_{v\in R}$.
As in \S\ref{ss:main}, the vector $f$ is right
$K_v$-invariant for every $v\in R$.

For each $v\in R$, fix a model hyperspecial pair
$(H_v,K_{H,v})$ associated with $\varepsilon_v$,
as in \S\ref{ss:good}.
Let $\sphdual{v}$ be its standard spherical
parameter space and let $\mu_v$ be the restriction
measure associated with $\Pi_v$, as constructed
in Section~\ref{sec:local}.

Put
\[
  H_R=\prod_{v\in R}H_v,\qquad
  K_{H,R}=\prod_{v\in R}K_{H,v},
\]
and
\[
  \sphdual{R}=\prod_{v\in R}\sphdual{v},
  \qquad
  \mu_R=\bigotimes_{v\in R}\mu_v.
\]
We normalize Haar measure on each $H_v$ by
$\vol(K_{H,v})=1$ and give $H_R$ the product
measure.
Thus $\mu_R$ is a probability measure on the
compact space $\sphdual{R}$.

For each admissible line $Fx$, the restriction
of $f$ to $\quot{\Hx}$ determines a finite
positive measure on $\sphdual{R}$, whose weights
are the squared norms of its automorphic isotypic
projections.

We first prove that these measures, after
normalization, converge weakly to $\mu_R$
as $\cpl(Fx)\to\infty$
(Theorem~\ref{thm:spectral}).
The effective estimate for spherical Hecke
observables follows from the equidistribution
theorem of Section~\ref{sec:equi}.
We then use Corollary~\ref{cor:local} and the
genericity criterion of Lemma~\ref{lem:exponent}
to select an automorphic summand with generic
global Arthur parameter, prescribed local spectral
conditions and a nonzero period against $f$
(Theorem~\ref{thm:selection}). Corollary~\ref{cor:full-weight}
shows that asymptotically all the period weight lies on summands
whose standard parameters are tempered with simple spectrum
at every place in $R$.

\subsection{Spectral weights}\label{ss:weights}

Fix an admissible line $Fx$. The restriction $r_xf=f|_{\quot{\Hx}}$
is smooth and square-integrable since $\quot{\Hx}$ is compact.
In the discrete decomposition
\[
  L^2(\quot{\Hx})=\widehat{\bigoplus}_{\sigma} L^2_\sigma,
\]
$\sigma$ runs over the isomorphism classes of irreducible
unitary representations of $\Hx(\A)$ that occur, and
$\pr_\sigma$ denotes orthogonal projection onto the full
$\sigma$-isotypic space $L^2_\sigma$.

The period $\Per_x(f,\varphi)=\langle r_xf,\varphi\rangle$
extends continuously to $L^2(\quot{\Hx})$ in the second variable.
For any orthonormal basis $(\varphi_{\sigma,j})_j$ of $L^2_\sigma$,
the \emph{spectral weight} is therefore
\[
  w_x(\sigma):=\lVert\pr_\sigma(r_xf)\rVert^2
  =\sum_j\lvert\Per_x(f,\varphi_{\sigma,j})\rvert^2.
\]
This includes every automorphic copy of $\sigma$. Parseval gives
\begin{equation}\label{eq:parseval}
  \sum_\sigma w_x(\sigma)
  =\lVert r_xf\rVert^2
  =\int_{\quot{\Hx}}|f(h)|^2\,dh.
\end{equation}

\subsubsection*{Local transport}
For $v\in R$, put $K_{x,v}=\Hx(F_v)\cap K_v$.
By admissibility and Lemma~\ref{lem:goodplace}, some
$k_{x,v}\in K_v$ carries $F_vx$ onto the model line $F_vx_v$.
Conjugation by $k_{x,v}$ identifies
$(\Hx(F_v),K_{x,v})$ with $(H_v,K_{H,v})$ and preserves
Haar measure when $\vol(K_{x,v})=\vol(K_{H,v})=1$.

For another choice $k'_{x,v}$, the element $k'_{x,v}k_{x,v}^{-1}$
stabilizes the model line. Relative to
$L_v=\cO_v x_v\perp M_{x_v}$, the elements of this stabilizer
in $K_v$ are exactly
\[
  \operatorname{diag}(\det u,u),\qquad u\in\Or(M_{x_v}).
\]
Indeed, the sign on the line is forced by determinant one.
On $H_v$ the resulting action is conjugation by $u$.
If $M_{x_v}$ has odd rank, $(\det u)u\in K_{H,v}$
induces the same conjugation. In even rank the action can be outer.

By \S\ref{ss:satake}, a $K_{x,v}$-spherical $\sigma_v$ thus has a
transported standard Satake parameter $B_{\sigma,v}\in\sphdual{v}$
independent of $k_{x,v}$. Likewise, for
$h_v\in\Hecke_v=\Hstd(H_v,K_{H,v})$, the pullback
\[
  h_v^x(y)=h_v(k_{x,v}yk_{x,v}^{-1})
\]
is independent of this choice and acts on the spherical line
of $\sigma_v$ by $\widehat h_v(B_{\sigma,v})$.

For $h=\bigotimes_{v\in R}h_v$ in
$\Hecke_R=\bigotimes_{v\in R}\Hecke_v$, put
\[
  h^x=\bigotimes_{v\in R}h_v^x,\qquad
  \widehat h(B)=\prod_{v\in R}\widehat h_v(B_v)
  \quad(B\in\sphdual{R}),
\]
and extend linearly. By \S\ref{ss:satake} these transforms
form a unital self-adjoint algebra separating points of
$\sphdual{R}$, hence are uniformly dense in $C(\sphdual{R})$
by Stone--Weierstrass.

\subsubsection*{The period-weighted spectral measure}
Since $f$ is fixed by $\prod_{v\in R}K_v$, its restriction is
fixed by $K_{x,R}=\prod_{v\in R}K_{x,v}$. The same holds for
every $\pr_\sigma(r_xf)$ since the projections commute with
right translation.

Let $\mathcal A_x(R)$ denote the set of
isomorphism classes $\sigma$ occurring in
$L^2(\quot{\Hx})$ for which
$\sigma_v^{K_{x,v}}\ne0$ at every $v\in R$.
Write $m(\sigma)$ for the automorphic multiplicity of $\sigma$
and $\sigma^R$ for the restricted tensor product of its local factors
outside $R$. Averaging over $K_{x,R}$ in each copy gives
\[
  (L^2_\sigma)^{K_{x,R}}\simeq
  \left(\bigotimes_{v\in R}\sigma_v^{K_{x,v}}\right)
  \widehat\otimes\sigma^R\otimes\C^{m(\sigma)}.
\]
It follows that
\[
  w_x(\sigma)=0
  \qquad\text{if }\sigma\notin\mathcal A_x(R).
\]
For $\sigma\in\mathcal A_x(R)$, put
\[
  B_\sigma=(B_{\sigma,v})_{v\in R}
  \in\sphdual{R}.
\]

We define the \emph{period-weighted spectral
measure} on $\sphdual{R}$ by
\[
  \mathfrak m_x
  =\sum_{\sigma\in\mathcal A_x(R)}
    w_x(\sigma)\delta_{B_\sigma}.
\]
It is a finite positive measure with total mass
\[
  \mathfrak m_x(\sphdual{R})
  =\lVert r_xf\rVert^2.
\]

With the product Haar measure, the bounded operator
\[
  (R(h^x)\psi)(g)=
  \int_{\prod_{v\in R}\Hx(F_v)}h^x(y)\psi(gy)\,dy
\]
acts on $(L^2_\sigma)^{K_{x,R}}$ by $\widehat h(B_\sigma)$
for $\sigma\in\mathcal A_x(R)$, since each local spherical
line contributes the same scalar in every copy.
Orthogonality therefore gives
\begin{equation}\label{eq:spectral-side}
  \langle R(h^x)r_xf,r_xf\rangle_{\quot{\Hx}}
  =\sum_{\sigma\in\mathcal A_x(R)} w_x(\sigma)\widehat h(B_\sigma)
  =\int_{\sphdual{R}}\widehat h\,d\mathfrak m_x.
\end{equation}
The series converges absolutely by \eqref{eq:parseval} and
boundedness of $\widehat h$.

\subsection{Transport to the ambient group}
\label{ss:transport}

View $H_R$ as a subgroup of $G(\A)$ via the fixed local models,
with identity components outside $R$. For $h\in\Hecke_R$ put
\begin{equation}\label{eq:Phi}
  \Phi_h(g)=\int_{H_R} h(y)f(gy)\overline{f(g)}\,dy.
\end{equation}
This function is independent of $Fx$. Compact support and right
$K_{H,R}$-invariance give a finite expansion
$h=\sum_{j=1}^N c_j\mathbf 1_{b_jK_{H,R}}$. Since $f$ is right
$K_{H,R}$-invariant and $\vol(K_{H,R})=1$, we obtain the
smooth function
\[
  \Phi_h(g)=\sum_{j=1}^N c_j f(gb_j)\overline{f(g)}.
\]

\begin{lemma}\label{lem:transport}
Fix an admissible line $Fx$ and let $k_x=(k_{x,v})_{v\in R}$ be the element
of $G(\A)$ determined by the choices in
\S\ref{ss:weights}, with identity components
outside $R$.
Then $k_x\in K_0$, where $K_0$ is the compact
group of \S\ref{ss:equi-statement}.
For every $h\in\Hecke_R$, we have
\[
\begin{aligned}
  \int_{\sphdual{R}}\widehat h\,d\mathfrak m_x
  &=
  \langle R(h^x)r_xf,r_xf\rangle_{\quot{\Hx}}\\
  &=
  \int_{\quot{\Hx}}\Phi_h(gk_x^{-1})\,dg.
\end{aligned}
\]
\end{lemma}

\begin{proof}
We have $k_x\in\prod_{v\in R}K_v\subset K_0$, and the first
equality is \eqref{eq:spectral-side}. For the second, substitute
$y'=k_xyk_x^{-1}$ using the Haar normalization in \S\ref{ss:weights}.
Right $k_x$-invariance of $f$ gives
\begin{align*}
 (R(h^x)r_xf)(g)\overline{r_xf(g)}
 &=\int_{H_R}h(y')f(gk_x^{-1}y'k_x)\overline{f(g)}\,dy'\\
 &=\int_{H_R}h(y')f(gk_x^{-1}y')\overline{f(gk_x^{-1})}\,dy'\\
 &=\Phi_h(gk_x^{-1}).
\end{align*}
Integrating over $g\in\quot{\Hx}$ and using the
definition of the $L^2$-inner product gives the
second equality.
\end{proof}

\begin{lemma}\label{lem:ambient}
For every $h\in\Hecke_R$, we have
\[
  \int_{\quot{G}}\Phi_h(g)\,dg
  =
  \lVert f\rVert^2
  \int_{\sphdual{R}}\widehat h\,d\mu_R.
\]
In particular, if $h=\bigotimes_{v\in R}h_v$,
then
\[
  \int_{\quot{G}}\Phi_h(g)\,dg
  =
  \lVert f\rVert^2
  \prod_{v\in R}
    \int_{\sphdual{v}}\widehat h_v\,d\mu_v.
\]
\end{lemma}

\begin{proof}
It suffices by linearity to take $h=\bigotimes_{v\in R}h_v$.
By compactness of $\quot{G}$ and compact support of $h$, Fubini
applied to \eqref{eq:Phi} gives
\[
  \int_{\quot{G}}\Phi_h(g)\,dg
  =\int_{H_R}h(y)\langle\Pi(y)f,f\rangle\,dy.
\]
Write $\Pi=\Pi_R\widehat\otimes\Pi^R$, with
$\Pi_R=\bigotimes_{v\in R}\Pi_v$ and $\Pi^R$ the remaining
factors. Choose a unit vector $e_v$ on each spherical line
$\Pi_v^{K_v}$. For $K_R=\prod_{v\in R}K_v$ we have
$\Pi_R^{K_R}=\C e_R$ with $e_R=\bigotimes_{v\in R}e_v$.
Thus $f\in\Pi^{K_R}$ has the form $e_R\otimes f^R$ with
$\lVert f^R\rVert=\lVert f\rVert$, without any factorization
assumption on $f^R$. For $y\in H_R$ this gives
\[
  \langle\Pi(y)f,f\rangle
  =\lVert f\rVert^2\prod_{v\in R}\Xi_{\Pi_v}(y_v).
\]
Each $\widehat h_v$ descends to standard parameters by
\S\ref{ss:satake}. Hence \eqref{eq:mu-hecke} and the push-forward
in \S\ref{ss:local-statement} give
\[
  \int_{H_v}h_v(y_v)\Xi_{\Pi_v}(y_v)\,dy_v
  =\int_{\sphdual{v}}\widehat h_v\,d\mu_v.
\]
Taking the product over $R$ proves both identities.
\end{proof}

\subsection{The spectral limit}\label{ss:limit}

\begin{theorem}\label{thm:spectral}
Let $\delta>0$ and $C>0$ be the constants of
Theorem~\ref{thm:equi}.
For every $(R,\varepsilon)$-admissible line $Fx$
and every $h\in\Hecke_R$, we have
\[
\begin{aligned}
  &\left|
    \int_{\sphdual{R}}\widehat h\,d\mathfrak m_x
    -\lVert f\rVert^2
      \int_{\sphdual{R}}\widehat h\,d\mu_R
  \right|\\
  &\qquad\leq
  C\,\Sob(\Phi_h)\,\cpl(Fx)^{-\delta}.
\end{aligned}
\]

Consequently, as $\cpl(Fx)\to\infty$ along
$(R,\varepsilon)$-admissible lines, the finite
positive measures $\mathfrak m_x$ converge weakly
to $\lVert f\rVert^2\mu_R$.

Their total masses satisfy
\[
  \lVert r_xf\rVert^2
  =
  \lVert f\rVert^2
  +O_f\bigl(\cpl(Fx)^{-\delta}\bigr),
\]
with the ambient data fixed.
In particular, $r_xf\ne0$ for all sufficiently
large $\cpl(Fx)$, and the normalized probability
measures satisfy
\[
  \frac{\mathfrak m_x}{\lVert r_xf\rVert^2}
  \Longrightarrow\mu_R.
\]
\end{theorem}

\begin{proof}
By Lemmas~\ref{lem:transport} and~\ref{lem:ambient},
the difference in the estimate is
\[
  \int_{\quot{\Hx}}\Phi_h(gk_x^{-1})\,dg
  -\int_{\quot{G}}\Phi_h(g)\,dg.
\]
Theorem~\ref{thm:equi} applies uniformly in $Fx$,
since $k_x^{-1}\in K_0$ and $\Phi_h$ is a fixed
smooth function on $\quot{G}$.

For the unit $h_0=\mathbf 1_{K_{H,R}}$ we have
$\widehat h_0=1$ and $\Phi_{h_0}=|f|^2$ by \eqref{eq:Phi}.
Since $\mu_R$ is a probability measure, we obtain
\[
  \left|\mathfrak m_x(\sphdual{R})-\lVert f\rVert^2\right|
  \leq C\,\Sob(|f|^2)\,\cpl(Fx)^{-\delta}.
\]
This proves the mass asymptotic and bounds the masses uniformly
for large $\cpl(Fx)$.

Given $a\in C(\sphdual{R})$ and $\epsilon>0$, choose
$h\in\Hecke_R$ with $\lVert a-\widehat h\rVert_\infty<\epsilon$
by \S\ref{ss:weights}. Replacing $a$ by $\widehat h$ in the
two integrals below costs at most
$\epsilon(\mathfrak m_x(\sphdual{R})+\lVert f\rVert^2)$ in total.
The estimate for this fixed $h$ therefore gives
\[
  \limsup_{\cpl(Fx)\to\infty}
  \left|\int a\,d\mathfrak m_x
        -\lVert f\rVert^2\int a\,d\mu_R\right|
  \leq 2\epsilon\lVert f\rVert^2.
\]
Letting $\epsilon\to0$ proves weak convergence. The masses
$\lVert r_xf\rVert^2$ tend to $\lVert f\rVert^2>0$, so division
by them gives the normalized limit.
\end{proof}

By Proposition~\ref{prop:full-support}, the normalized limiting
measure in Theorem~\ref{thm:spectral} is
\[
  \mu_R=\left(\prod_{v\in R}s_{H_v}\right)_*
         \bigotimes_{v\in R}\bigl(I_{\Pi_v}\,\nu_{H_v}\bigr).
\]
Thus the local factors are spherical Plancherel measures weighted
by the integrals in \eqref{eq:local-period} and pushed forward
to standard parameters. Remark~\ref{rem:euler} evaluates the
weights in terms of local $L$-factors.

For the normalized estimate \eqref{eq:intro-limit}, put
$\alpha_h=\int\widehat h\,d\mu_R$ and apply
Theorem~\ref{thm:spectral} to $h-\alpha_hh_0$, whose transform
has mean zero. For $\cpl(Fx)$ large enough that
$\lVert r_xf\rVert^2\geq\lVert f\rVert^2/2$, this gives
\[
  \left|\frac{\int\widehat h\,d\mathfrak m_x}{\lVert r_xf\rVert^2}
         -\alpha_h\right|
  \leq \frac{2C}{\lVert f\rVert^2}
       \Sob\bigl(\Phi_{h-\alpha_hh_0}\bigr)\,\cpl(Fx)^{-\delta}.
\]
The level and $C^1$-norm in \eqref{eq:test-size} depend on the
chosen Hecke function. The approximation argument gives no rate
for general continuous functions.

\subsection{Selection of summands}\label{ss:selection}

\begin{proposition}\label{prop:selection}
Let $\Omega\subset\sphdual{R}$ be an open set
with $\mu_R(\Omega)>0$.
There exists a constant
$D_0=D_0(F,V,L,f,R,\varepsilon,\Omega)$
such that for every $(R,\varepsilon)$-admissible
line $Fx$ with $\cpl(Fx)\geq D_0$, we have
\[
  \mathfrak m_x(\Omega)>0.
\]
In particular, there exists
$\sigma\in\mathcal A_x(R)$ such that
\[
  w_x(\sigma)>0,\qquad B_\sigma\in\Omega.
\]
\end{proposition}

\begin{proof}
By inner regularity and Urysohn's lemma, choose a continuous
$\chi:\sphdual{R}\to[0,1]$ supported in $\Omega$ with
$m=\int\chi\,d\mu_R>0$. Put $\eta=m/4$. By \S\ref{ss:weights}
we can choose $h\in\Hecke_R$ with
\[
  \lVert\widehat h-(\chi-2\eta)\rVert_\infty\leq\eta.
\]
We may take $h$ self-adjoint, since replacing it by
$(h+h^*)/2$ takes the real part of its transform.
The shift by $2\eta$ ensures that
\begin{equation}\label{eq:margin}
  \widehat h\leq-\eta\quad\text{off }\Omega,
  \qquad
  \int\widehat h\,d\mu_R\geq m-3\eta=\eta.
\end{equation}

Choose a positive integer $c$ clearing the denominators of
the $b_j^{\pm1}$ in \S\ref{ss:transport}. The proof of
Lemma~\ref{lem:compact-test} gives $\ell(\Phi_h)\leq c^2\ell(f)$,
and $\|\Phi_h\|_{C^1}$ is finite by compactness of $\quot{G}$.
Theorem~\ref{thm:spectral} gives
\[
  \int\widehat h\,d\mathfrak m_x
  \geq\eta\lVert f\rVert^2-C\,\Sob(\Phi_h)\,\cpl(Fx)^{-\delta}.
\]
The right-hand side is at least $\eta\lVert f\rVert^2/2>0$ whenever
\begin{equation}\label{eq:threshold}
  \cpl(Fx)\geq D_0:=
  \max\left\{1,\,
    \left(\frac{2C\,\Sob(\Phi_h)}
                {\eta\,\lVert f\rVert^2}\right)^{1/\delta}
  \right\}.
\end{equation}
Since $\widehat h\leq\chi-\eta\leq\mathbf 1_\Omega-\eta$,
for $\cpl(Fx)\geq D_0$ we obtain
\[
  \mathfrak m_x(\Omega)
  \geq \int\widehat h\,d\mathfrak m_x+\eta\lVert r_xf\rVert^2
  \geq \frac{\eta}{2}\lVert f\rVert^2+\eta\lVert r_xf\rVert^2.
\]
Thus $\Omega$ carries at least a proportion $\eta$ of the total
period weight. In particular, some $\sigma\in\mathcal A_x(R)$
with $B_\sigma\in\Omega$ has positive weight.
\end{proof}

Weak convergence alone gives qualitative selection by the
Portmanteau theorem. The margin in \eqref{eq:margin} yields
the threshold \eqref{eq:threshold}, whose dependence on $\Omega$
is through the choices of $\chi$ and $h$.

\begin{remark}\label{rem:nonsplit}
Theorem~\ref{thm:spectral} and Proposition~\ref{prop:selection}
use neither \ref{H2} nor genericity of the parameter of $\Pi$.
They hold for any totally definite $V$ of dimension at least five
with $f$ spherical at the selected good places, using the models of
Lemma~\ref{lem:goodplace} and the restriction measures of
Section~\ref{sec:local}. At a selected place $v$ where $V_v$
has maximal Witt index and $\expo(\Pi_v)<\tfrac12$,
Proposition~\ref{prop:full-support} gives full tempered support
after passage to standard parameters. Below we use this fact at
every selected place and the global classification to deduce
genericity from one place.
\end{remark}

\begin{proposition}\label{prop:generic}
Fix an admissible line $Fx$ and let $\sigma$ be an irreducible automorphic
representation of $\Hx(\A)$ occurring in
$L^2(\quot{\Hx})$.
Suppose that, for some $v\in R$, the component
$\sigma_v$ is $K_{x,v}$-spherical and its
transported standard Satake parameter satisfies
\[
  \expo(B_{\sigma,v})<\tfrac12.
\]
Then the global Arthur parameter of $\sigma$
is generic.
\end{proposition}

\begin{proof}
Lemma~\ref{lem:complement} puts $\Hx$ in the range of
Theorem~\ref{thm:taibi}, and Lemma~\ref{lem:goodplace}
makes $K_{x,v}$ hyperspecial. Transport preserves the standard
Satake exponent, so $\expo(\sigma_v)=\expo(B_{\sigma,v})<\tfrac12$.
The result follows from Lemma~\ref{lem:exponent}.
\end{proof}

\begin{theorem}\label{thm:selection}
Let $R$ be nonempty. For each $v\in R$ let $\Omega_v$ be a
nonempty relatively open subset of $\sphdual{v}^{\mathrm{temp}}$.
There exists a constant $D_0$, depending on
$F$, $V$, $L$, $f$, $R$, $\varepsilon$ and the
open sets $\Omega_v$, such that for every
$(R,\varepsilon)$-admissible line $Fx$ with
$\cpl(Fx)\geq D_0$, there exist an irreducible
automorphic realization
\[
  \sigma\subset L^2(\quot{\Hx})
\]
and a smooth vector $\varphi\in\sigma$ with
the following properties:
\begin{enumerate}[label=\textup{(\roman*)}]
\item The global Arthur parameter of $\sigma$
is generic.

\item For every $v\in R$, the component
$\sigma_v$ is $K_{x,v}$-spherical and tempered, and
$B_{\sigma,v}$ belongs to $\Omega_v$ and has simple spectrum.

\item $\Per_x(f,\varphi)\ne0$.
\end{enumerate}
\end{theorem}

\begin{proof}
Write $\Omega_v=O_v\cap\sphdual{v}^{\mathrm{temp}}$ with
$O_v$ open in $\sphdual{v}$. By Lemma~\ref{lem:open-temp},
\[
  U_v=\Omega_v\cap\sphdual{v}^{\mathrm{temp},*}
     =O_v\cap\sphdual{v}^{\mathrm{temp},*}
\]
is nonempty and open in $\sphdual{v}$. Since it meets the
support of $\mu_v$ by Corollary~\ref{cor:local}, it has positive
measure. Apply Proposition~\ref{prop:selection} to
$\prod_{v\in R}U_v$, an open set of positive $\mu_R$-measure.
For every admissible line above the resulting threshold this
gives $\sigma\in\mathcal A_x(R)$ satisfying (ii) with
$w_x(\sigma)>0$. At any $v\in R$ we have
$\expo(B_{\sigma,v})=0$, so Proposition~\ref{prop:generic}
gives (i).

The weight belongs to an isomorphism class. To choose a
realization, write the full isotypic space as an orthogonal
Hilbert sum of irreducible realizations
\[
  L^2_\sigma=\widehat{\bigoplus}_j\mathcal V_{\sigma,j},
  \qquad w_x(\sigma)=\sum_j\lVert P_j(r_xf)\rVert^2,
\]
where $P_j$ projects onto $\mathcal V_{\sigma,j}$.
Since $w_x(\sigma)>0$, some $\varphi=P_j(r_xf)$ is nonzero.
The bounded projection $P_j$ commutes with right translation
and therefore preserves smooth vectors. Thus $\varphi$ is smooth
in this realization, and orthogonality gives
\[
  \Per_x(f,\varphi)=\langle r_xf,\varphi\rangle
  =\lVert\varphi\rVert^2>0.
  \qedhere
\]
\end{proof}

\begin{corollary}[Period-weighted density one]\label{cor:full-weight}
Suppose $R\ne\varnothing$. Let $\mathcal T_x(R)$ consist of the
classes $\sigma\in\mathcal A_x(R)$ with $w_x(\sigma)>0$ such that
$B_{\sigma,v}$ is tempered with simple spectrum for every $v\in R$.
Then along the admissible lines,
\begin{equation}\label{eq:full-weight}
  \lim_{\cpl(Fx)\to\infty}
  \frac{\displaystyle\sum_{\sigma\in\mathcal T_x(R)}w_x(\sigma)}
       {\lVert r_xf\rVert^2}=1.
\end{equation}
Every class in $\mathcal T_x(R)$ has generic global Arthur
parameter and admits a realization with a smooth vector
$\varphi$ such that $\Per_x(f,\varphi)\ne0$.
\end{corollary}

\begin{proof}
The set $U_R=\prod_{v\in R}\sphdual{v}^{\mathrm{temp},*}$ is
open in $\sphdual{R}$ by Lemma~\ref{lem:open-temp} and has
$\mu_R$-measure one by Corollary~\ref{cor:local}. The numerator
of \eqref{eq:full-weight} is $\mathfrak m_x(U_R)$.
By Theorem~\ref{thm:spectral} the normalized measures are
eventually defined and converge weakly to $\mu_R$.
Portmanteau gives a lower limit of at least one, while
Parseval bounds the ratio by one. Proposition~\ref{prop:generic}
and the last paragraph of the proof of Theorem~\ref{thm:selection}
give the remaining assertions.
\end{proof}

The denominator in \eqref{eq:full-weight} includes the entire
spectrum in \eqref{eq:parseval}, including one-dimensional
representations. The assertion concerns the squared norms of
isotypic projections and gives no unweighted counting asymptotic.
For this limit, absolute continuity in Theorem~\ref{thm:local}
suffices. Full support is used to reach every prescribed open set
in Theorem~\ref{thm:selection}.

\begin{remark}[Nonconcentration at a fixed place]\label{rem:nonconcentration}
Fix $v\in R$. Grouping summands by their standard parameter at
$v$, we have
\[
  \lim_{\cpl(Fx)\to\infty}
  \sup_{B\in\sphdual{v}}
  \frac{\displaystyle
    \sum_{\substack{\sigma\in\mathcal A_x(R)\\ B_{\sigma,v}=B}}
    w_x(\sigma)}
  {\lVert r_xf\rVert^2}=0.
\]
In particular, $\sup_\sigma w_x(\sigma)/\lVert r_xf\rVert^2\to0$.

Indeed, the fraction is $\nu_{x,v}(\{B\})$, where $\nu_{x,v}$
is the $v$-th marginal of $\mathfrak m_x/\lVert r_xf\rVert^2$.
By Theorem~\ref{thm:spectral}, $\nu_{x,v}\Longrightarrow\mu_v$.
Given $\epsilon>0$, each point has a closed neighbourhood of
$\mu_v$-measure less than $\epsilon$ since $\mu_v$ has no atoms
by Corollary~\ref{cor:local}. Finitely many such neighbourhoods
cover $\sphdual{v}$ by compactness; call them $C_1,\dots,C_N$.
By Portmanteau, each has $\nu_{x,v}$-measure less than $\epsilon$
for all sufficiently large $\cpl(Fx)$. Thus
\[
  \sup_{B\in\sphdual{v}}\nu_{x,v}(\{B\})
  \leq\max_{1\leq i\leq N}\nu_{x,v}(C_i)
  <\epsilon
\]
for all sufficiently large $\cpl(Fx)$.
Corollary~\ref{cor:fixed-places} gives the rate
$O((\log \cpl(Fx))^{-s_v})$ for this supremum, where
$s_v=\operatorname{rank}_{F_v}H_v$.
\end{remark}

\section{Central values and proof of the main theorem}
\label{sec:central}

We identify the periods in Theorem~\ref{thm:selection} with
Bessel periods of index zero and apply Jiang and Zhang's
theorem to deduce central nonvanishing.

\subsection{Bessel periods of index zero}
\label{ss:bessel}

Jiang and Zhang \cite[\S2]{JZ20} associate to a
cuspidal automorphic representation of a special
orthogonal group a family of Bessel modules
obtained from its Bessel--Fourier coefficients.
The indices of these coefficients range from
zero to the Witt index of the underlying
quadratic space.

In our setting, $V$ is anisotropic over $F$,
by \ref{H1}. Thus its Witt index over $F$ is
zero, and only the index-zero Bessel module
occurs.

Fix a nonzero vector $x\in V(F)$.
The orthogonal decomposition
\[
  V=x^\perp\perp Fx
\]
determines the subgroup
$\Hx=\SO(x^\perp)$.
At index zero the unipotent subgroup and its
character are trivial, so the coefficient of
a smooth form $u\in\Pi$ is $u$ itself.
The character is stabilized by all of $G$.
The choice of $x$ in the adjacent pair specifies
the subgroup $\Hx$ on which we evaluate this
coefficient, giving
\[
  r_xu=u|_{\quot{\Hx}}.
\]
The subgroup, restriction and period depend
only on the line $Fx$.

The corresponding Bessel module is therefore
\[
  \mathcal B_x(\Pi)
  =\{r_xu:u\in\Pi^\infty\}
  \subset L^2(\quot{\Hx}),
\]
where $\Pi^\infty$ denotes the space of smooth
automorphic vectors in the fixed realization
$\Pi$.

For every $x$ this space is nonzero. Indeed, if $u(g)\ne0$,
the right translate $u(\,\cdot\,g)$ restricts to a function
nonzero at the identity. This argument varies the vector and
gives no information about generic summands.

This space is invariant under the right action
of $\Hx(\A)$, but need not be closed in
$L^2(\quot{\Hx})$.
Its Hilbert-space closure consequently admits
an orthogonal decomposition into irreducible
automorphic representations.

For an irreducible automorphic realization
$\sigma\subset L^2(\quot{\Hx})$, the nonvanishing
of the orthogonal projection of $\mathcal B_x(\Pi)$
onto $\sigma$ is equivalent to the existence
of smooth vectors $u\in\Pi$ and $\varphi\in\sigma$
such that
\[
  \Per_x(u,\varphi)
  =
  \int_{\quot{\Hx}}
    u(h)\overline{\varphi(h)}\,dh
  \ne0.
\]
This is the index-zero Bessel period, or
equivalently the Gross--Prasad period
\eqref{eq:period}, for the adjacent orthogonal
pair $(G,\Hx)$.

Both groups are anisotropic over $F$. Their
automorphic quotients are compact and their
automorphic representations are cuspidal.

Since $V=x^\perp\perp Fx$, the pair $(G,\Hx)$ is
relevant in the sense of \cite[\S2]{GGP12} and
\cite[\S2.1]{JZ20}. We also verify that it is a relevant
pure inner form of a quasi-split pair, as in the setup
of \cite[\S4.1]{JZ20}.

Put $W=x^\perp$ and choose
a space $V^*$ of dimension $d$, determinant
class $\det V$ and Witt index $r$. In odd
dimension take
$\mathbb H^r\perp\langle(-1)^r\det V\rangle$,
and in even dimension take $\mathbb H^r$,
using Proposition~\ref{prop:existence}.
A hyperbolic plane represents $Q(x)$, so we may
choose $x^*\in V^*(F)$ of this norm.
Intersecting a maximal isotropic subspace of
$V^*$ with $W^*=(x^*)^\perp$ gives a totally
isotropic subspace of dimension at least $r-1$.
Thus $\SO(V^*)$ and $\SO(W^*)$ are quasi-split.

The determinant classes of $W^*$ and $W$ agree.
Hence an isometry $i:W^*_{\overline F}\to W_{\overline F}$
has determinant in $F^\times$ in rational bases,
since its square is the ratio of the Gram
determinants. The cocycle $\gamma\mapsto i^{-1}{}^\gamma i$
therefore takes values in $\SO(W^*)$.
Extending $i$ by $x^*\mapsto x$ gives the same
cocycle inside $\SO(V^*)$, with the complementary
line fixed. This proves the asserted relevance.

\subsection{The theorem of Jiang and Zhang}
\label{ss:JZ}

We use the implication from a nonzero period to a nonzero central
value in the following index-zero case.

\begin{theorem}[Jiang--Zhang {\cite[Theorem~5.7]{JZ20}}]
\label{thm:JZ}
Let $(G,\Hx)$ be a relevant pair of special
orthogonal groups associated with the inclusion
$x^\perp\subset V$.
Let $\Pi$ and $\sigma$ be irreducible cuspidal
automorphic realizations of $G$ and $\Hx$,
respectively, with relevant generic global
Arthur parameters.
If there exist smooth automorphic vectors
$u\in\Pi$ and $\varphi\in\sigma$ such that
\[
  \Per_x(u,\varphi)\ne0,
\]
then $L(s,\Pi\times\sigma)$ is holomorphic
and nonzero at $s=\tfrac12$.
\end{theorem}

\subsubsection*{Application to the selected periods}
Let $\sigma$ and $\varphi\in\sigma$ be as in
Theorem~\ref{thm:selection}. By Section~\ref{ss:bessel}, the
pair $(G,\Hx)$ is relevant, both representations are cuspidal
and the nonzero period $\Per_x(f,\varphi)$ is a Bessel period of index zero.

Relevance of the parameters follows from the classification.
By \ref{H1}, \ref{H2} and Lemma~\ref{lem:complement}, both groups
are compact at every real place and quasi-split at every finite
place. The classification used in the proof of
Theorem~\ref{thm:taibi} places $\Pi$ and $\sigma$ in packets
on $G$ and $\Hx$, respectively. Their parameters are therefore
relevant to these inner forms \cite[\S2.2]{JZ20}.

The parameter of $\Pi$ is generic by hypothesis and that of
$\sigma$ by Theorem~\ref{thm:selection}. Thus Theorem~\ref{thm:JZ}
applies to the chosen realizations, without any multiplicity-one
assumption, and gives
\[
  L(\tfrac12,\Pi\times\sigma)\ne0.
\]
For $R\ne\varnothing$, Corollary~\ref{cor:full-weight} gives
both genericity and a realization with a nonzero period for every
class $\sigma\in\mathcal T_x(R)$. The same argument therefore
gives central nonvanishing for every class in the numerator
of \eqref{eq:full-weight}, accounting for asymptotically all
the period weight.

\subsubsection*{Two inputs to Jiang and Zhang's proof}
We invoke Theorem~\ref{thm:JZ} only to deduce central nonvanishing.
The preceding argument verifies its stated hypotheses.
In their proof Jiang and Zhang cite an outline for the
classification of non-quasi-split orthogonal groups and defer
the full unramified computation for non-split groups. We discuss
the sources for both inputs in our setting.

\emph{Classification and local packets.}
For orthogonal groups that are not quasi-split, Jiang and Zhang refer to the
outline in \cite[Chapter~9]{Art13} (see \cite[p.~740]{JZ20}).
In our setting the classification cited above supplies the
parameters of \cite[Theorem~2.1]{JZ20}. The only point requiring
clarification is that Theorem~\ref{thm:taibi}\ref{taibi:a}
is formulated in terms of irreducible subquotients, whereas
\cite[Theorem~B.2]{JZ20} uses membership in the local
$L$-packet. For generic global parameters, the irreducibility
of the corresponding standard modules removes this distinction.

At a finite place $v$, the localization for either group is an
$L$-parameter $\phi_v$ since the Arthur $\mathrm{SL}_2$ is trivial.
The standard transfer is an isobaric sum of unitary cuspidal
representations, so by the generic unitary classification for
general linear groups \cite[(B.6)]{JZ20},
\[
  \Std\circ\phi_v=\bigoplus_i A_i|\cdot|^{a_i},
  \qquad A_i\ \text{tempered},\quad a_i\in\mathbb R,\quad |a_i|<\tfrac12.
\]
By the symmetric or exterior square description in
Remark~\ref{rem:euler}, the adjoint factor at $s=1$ is a product
of tempered factors at $1+a_i+a_j>0$, hence is regular there.
Since both groups are quasi-split at $v$, the criterion of
Gan and Ichino \cite[\S B.2 and Proposition~B.1]{GI16} shows
that the packet contains a Whittaker-generic member. The given
local component need not itself be generic.

For bounded $\phi_v$ the packet is tempered. Otherwise, grouping
equal positive exponents identifies the inductions of
\cite[\S2.5]{Taibi19} with the standard modules of
\cite[(B.1)--(B.2)]{JZ20}. By \cite[Proposition~B.1]{JZ20}
these modules are irreducible. Each is therefore its own
Langlands quotient, so the given subquotient belongs to the
$L$-packet.

At real places the Adams--Johnson parameters have
trivial Arthur $\mathrm{SL}_2$ and hence are discrete tempered
parameters with the usual discrete series packets
\cite[\S\S3.2.1--3.2.2, Theorem~4.0.1 and Remark~4.0.2]{Taibi19}.
In even dimension we use the representative corresponding to the
given realization. The orthogonal outer action preserves the
standard parameter up to isomorphism.

\emph{Unramified computation.}
Jiang and Zhang use their Theorem~4.8 in (4.49) and defer
the full computation to joint work with Soudry, listed as
in preparation \cite[p.~781 and reference~43]{JZ20}.
When $d$ is odd, $\Hx$ can be quasi-split and non-split at
unramified places. Zhang \cite[Theorem~1.1 and Remark~1.2]{Zha22}
states the identity also in this case and outlines its proof.
With the Bessel functional normalized to take the value~$1$ on
the spherical vectors as in \cite[(4.2)]{Zha22}, the final display
of \cite[\S5]{Zha22} gives exactly the quotient in
\cite[(4.47)]{JZ20} in the same variable $s$. In Zhang's
Theorem~1.1 the corresponding variable is $s+\tfrac12$.

\subsection{Proof of Theorem~\ref{thm:main}}
\label{ss:proof-main}

Fix $M\geq1$. As in Theorem~\ref{thm:selection}, each
$U_v=\Omega_v\cap\sphdual{v}^{\mathrm{temp},*}$ is open in
$\sphdual{v}$ and has positive measure. By Corollary~\ref{cor:local}
the measure $\mu_v$ has no atoms. Choose $M$ distinct points of
its support in $U_v$ and pairwise disjoint open neighbourhoods
$U_{v,1},\ldots,U_{v,M}$ of these points inside $U_v$.

Apply Theorem~\ref{thm:selection} to each product
$\Omega^{(j)}=\prod_{v\in R}U_{v,j}$, $1\leq j\leq M$.
Each is open in $\sphdual{R}$, has positive $\mu_R$-measure
and consists of tempered parameters with simple spectrum.
The projections of these products onto each factor
$\sphdual{v}$ are pairwise disjoint, which ensures
distinctness at every prescribed place simultaneously.
Let $D_M$ be the maximum of the $M$ thresholds.
For every admissible line with $\cpl(Fx)\geq D_M$
we obtain realizations $\sigma_j$ and smooth vectors
$\varphi_j$ satisfying \ref{main:generic}--\ref{main:period}.

The parameters are generic by hypothesis and selection, and
relevant by Theorem~\ref{thm:taibi}. Applying
Theorem~\ref{thm:JZ} to each pair $(f,\varphi_j)$ gives
\ref{main:L}.

For each $v\in R$ the parameters $B_{\sigma_j,v}\in U_{v,j}$
are pairwise distinct. By Theorem~\ref{thm:taibi}\ref{taibi:b}
and genericity, $\Std(\sigma_j)_v$ is unramified with Satake
class $B_{\sigma_j,v}$. Thus the standard transfers are pairwise
non-isomorphic at each $v\in R$, and so are the $\sigma_j$.
\qed

\subsubsection*{Dependence of the threshold}
For each $j$ choose a continuous function
$\chi_j:\sphdual{R}\to[0,1]$ supported in $\Omega^{(j)}$
with $m_j=\int\chi_j\,d\mu_R>0$.
As in Proposition~\ref{prop:selection}, choose
a self-adjoint $h_j\in\Hecke_R$ with
\[
  \left\lVert\widehat h_j-(\chi_j-m_j/2)
  \right\rVert_\infty\leq m_j/4.
\]
Taking $\eta_j=m_j/4$ in \eqref{eq:threshold} gives
\[
  D_M=\max\left\{1,\,
    \max_{1\leq j\leq M}
    \left(\frac{8C\,\Sob(\Phi_{h_j})}
                {m_j\lVert f\rVert^2}\right)^{1/\delta}
  \right\}.
\]
Here $C$ and $\delta$ are as in Theorem~\ref{thm:equi}
and $\Phi_{h_j}$ is defined by \eqref{eq:Phi}.
All choices are independent of the line $Fx$.
The dependence of this threshold on $M$ is implicit in the
masses $m_j$ and the sizes $\Sob(\Phi_{h_j})$. A different
selection argument in \S\ref{ss:fixed-places} gives a sufficient
threshold of the form $\exp(C' M^{1/s_*})$, where
$s_*=\min_{v\in R}\operatorname{rank}_{F_v}H_v$.

\subsection{Proof of Corollary~\ref{cor:gsc}}
\label{ss:proof-gsc}

Fix $f$ as in the corollary and an $\cO$-lattice
$L\subset V$. Choose a good place $v_0$, take
$R=\{v_0\}$, fix a unit class $\varepsilon_{v_0}$,
and put $\Omega_{v_0}=\sphdual{v_0}^{\mathrm{temp}}$.

For each $M\geq1$, Lemma~\ref{lem:lines} gives
infinitely many admissible lines of complexity
at least $D_M$. On each such line,
Theorem~\ref{thm:main} supplies the $M$ realizations
and smooth vectors with the asserted periods,
central values and distinct transfers. For each $j$,
\[
  \langle r_xf,\varphi_j\rangle_{L^2(\quot{\Hx})}
  =\Per_x(f,\varphi_j)\ne0.
\]
Thus $\mathcal B_x(\Pi)$ has nonzero projection
onto each $\sigma_j$.

In particular, for any one of these data $x$ the
index-zero Bessel module is nonzero. Since $V$ has
Witt index zero, this is the first occurrence index
in the sense of \cite[Proposition~2.2]{JZ20}.
Theorem~\ref{thm:selection} and \S\ref{ss:bessel} already give
a cuspidal summand with generic parameter and nonzero Bessel
period. Its parameter is relevant to $\Hx$ by the classification,
as explained in \S\ref{ss:JZ}. Thus the Generic Summand Conjecture
\cite[Conjecture~2.3]{JZ20} in this setting follows independently
of Jiang and Zhang's central nonvanishing theorem.
\qed

\subsection{Infinite families of locally distinct standard transfers}
\label{ss:distinct}

Corollary~\ref{cor:gsc} already implies the existence
of infinitely many pairwise non-isomorphic standard
transfers with nonzero central values. The local
distinctness in Theorem~\ref{thm:main} allows us to
choose such an infinite family whose members are
pairwise distinguishable at every prescribed place,
while retaining the prescribed local conditions.

\begin{corollary}\label{prop:distinct}
Fix the data of Theorem~\ref{thm:main} and put
$N_H=2\lfloor(d-1)/2\rfloor$.
There exist admissible lines $Fx_j$ of strictly
increasing complexity and pairs $(\sigma_j,\varphi_j)$
satisfying \ref{main:generic}--\ref{main:L} on their
respective lines such that the isobaric representations
$\tau'_j=\Std(\sigma_j)$ of $\GL_{N_H}(\A)$ have
pairwise non-isomorphic components at every $v\in R$.
In particular,
\[
  L(\tfrac12,\Std(\Pi)\times\tau'_j)\ne0
  \qquad(j\geq1).
\]
\end{corollary}

\begin{proof}
At step $j$ put $M=|R|(j-1)+1$ and choose by
Lemma~\ref{lem:lines} an admissible line $Fx_j$ of complexity
at least $D_M$ and greater than all previous complexities.
Among the $M$ candidates supplied by Theorem~\ref{thm:main},
at most $j-1$ have a previously chosen parameter at any one
fixed place in $R$. Excluding these candidates for all $v\in R$
removes at most $|R|(j-1)$ of them. Choose a remaining candidate.
\end{proof}

We make no claim that the associated Rankin--Selberg
$L$-functions are pairwise distinct.

In odd ambient dimension $d=2r+1$ there is also
a second way to distinguish transfers. By
Lemma~\ref{lem:complement} and the determinant
condition in \S\ref{ss:arthur}, the central character
of $\Std(\sigma)$ is the quadratic character attached to
$(-1)^r\det(V)/Q(x)$ modulo squares.
Thus different norm square classes already force
distinct transfers.

\subsection{A power bound for distinct standard transfers}
\label{ss:power-growth}

Fix the data of Theorem~\ref{thm:main} and write $D=\cpl(Fx)$.
Let $N_x$ count the isomorphism classes of $\Std(\sigma)$
as $(\sigma,\varphi)$ ranges over the pairs on $\Hx$ satisfying
\ref{main:generic}--\ref{main:L} of that theorem with the given $f$.
We count each transfer once, irrespective of its period weight.

\begin{theorem}\label{thm:power-growth}
Let $\delta$ be as in Theorem~\ref{thm:equi}. For every admissible
line of sufficiently large complexity,
\[
   N_x \gg \frac{D^{\,2\delta/(2d-1)}}{\log D}.
\]
The implied constant and the threshold depend only on the fixed data.
\end{theorem}

All local conditions in \ref{main:local} are retained.
The transfers counted here may share local parameters at places
in $R$. Corollary~\ref{cor:fixed-places} gives a separate bound
for simultaneous separation at these places.
We make no claim about the number of distinct central values.
The uniform variance estimate below uses the Ichino--Ikeda
formula and its continuation in Remark~\ref{rem:euler}.
Theorem~\ref{thm:main} and Corollary~\ref{cor:fixed-places}
are independent of this evaluation.

\begin{proof}
The proof consists of three parts.
In paragraphs~1--2 we bound $N_x$ below by the number of
positive eigenvalues of a Hermitian $m\times m$ matrix $B_x$
of Hecke integrals at $m$ auxiliary places.
In paragraphs~3--5 we construct the auxiliary Hecke operators
and use a uniform variance bound to show that the main term
satisfies $B_0\geq(\gamma/2)I_m$.
In paragraphs~6--8 we estimate the entries of $B_x-B_0$
and use the Hilbert--Schmidt norm to show that all but
$o(m)$ eigenvalues of $B_x$ are positive.

\emph{1. Auxiliary places.}
Let $X$ be a fixed positive power of $D$, to be chosen at the end.
Choose $\xi\in Fx\cap L$ attaining $D$ and fix an integer $A\geq1$
with $AQ(L)\subseteq\cO$. Let $S$ consist of the good places
$v\notin R$ with $X<q_v\leq 2X$, $L_v=L_{0,v}$ in the coordinates
of \S\ref{ss:equi-statement}, and $v$ dividing neither $A$ nor
$AQ(\xi)$. Thus $Q(\xi)$ is a unit at each $v\in S$. Taking its
unit square class there makes $Fx$ admissible for the enlarged
data on $R\cup S$.

Apart from a fixed finite set we have excluded only the divisors
of $AQ(\xi)$. There are $O(\log D)$ of these since
$|\Nm(AQ(\xi))|=A^{[F:\Q]}D$. As $\log D=o(X/\log X)$,
the prime ideal theorem gives $m:=|S|\asymp X/\log X$.

\emph{2. Counting transfers by positive eigenvalues.}
Put $U=\prod_{v\in R}(\Omega_v\cap\sphdual{v}^{\mathrm{temp},*})$.
This set is open and has positive $\mu_R$-measure by
Lemma~\ref{lem:open-temp} and Corollary~\ref{cor:local}.
Fix a self-adjoint $h\in\Hecke_R$ as in \eqref{eq:margin}, so
that $b=\widehat h$ satisfies
\[
   b\leq0\ \text{off }U,\qquad
   \gamma=\lVert f\rVert^2\int b\,d\mu_R>0.
\]
For $v\in S$ take self-adjoint $T_v\in\Hecke_v$ with real transform
$P_v=\widehat T_v$. The column $P=(P_v)_{v\in S}$ depends only
on the $S$-coordinates, and $b$ only on $R$. Using \S\ref{ss:weights},
form
\[
   B_x=\int b\,PP^*\,d\mathfrak m_{x,R\cup S}
       =\sum_{\sigma\in\mathcal A_x(R\cup S)}
          c_\sigma p_\sigma p_\sigma^*,
\]
where $c_\sigma=w_x(\sigma)b(B_\sigma)$ and $p_\sigma=P(B_\sigma)$.
The sum converges absolutely by \eqref{eq:parseval} and boundedness
of the transforms for fixed $S$.

Since $b$ can change sign, we count positive eigenvalues.
Let $W$ be the span of the columns $p_\sigma$ with $c_\sigma>0$.
Then
\[
   z\in W^\perp \quad\Longrightarrow\quad
   z^*B_xz=\sum_{c_\sigma\leq0}c_\sigma|z^*p_\sigma|^2\leq0.
\]
The positive spectral subspace $E_+(B_x)$ therefore intersects
$W^\perp$ trivially, so $\dim E_+(B_x)\leq\dim W$.

If $c_\sigma>0$, then $w_x(\sigma)>0$ and the parameters at $R$
lie in $U$. Proposition~\ref{prop:generic} and the projection
argument of Theorem~\ref{thm:selection} give genericity and a
smooth vector with nonzero period. Section~\ref{ss:JZ} gives
central nonvanishing. By Theorem~\ref{thm:taibi}\ref{taibi:b}
and genericity, isomorphic standard transfers have identical
standard parameters at $S$, hence identical columns. Thus each
transfer contributes at most one dimension to $W$, and
\begin{equation}\label{eq:transfer-count}
    N_x\geq\dim W\geq\dim E_+(B_x).
\end{equation}

\emph{3. The main term.}
We now estimate the dimension on the right of
\eqref{eq:transfer-count}. Applying Theorem~\ref{thm:spectral}
entry by entry gives the main term
\[
   B_0=\|f\|^2\int b\,PP^*\,d(\mu_R\otimes\mu_S)
   =\gamma\int PP^*\,d\mu_S,\qquad
   \mu_S=\bigotimes_{v\in S}\mu_v.
\]
Put $\bar p_v=\int P_v\,d\mu_v$ and $\bar p=(\bar p_v)_{v\in S}$.
Independence gives $\int P_vP_w\,d\mu_S=\bar p_v\bar p_w$ for $v\ne w$.
On the diagonal we have
$\int P_v^2\,d\mu_v=\bar p_v^2+\operatorname{Var}_{\mu_v}(P_v)$.
Hence
\[
   B_0=\gamma\bigl(\operatorname{diag}_{v\in S}
      (\operatorname{Var}_{\mu_v}P_v)+\bar p\bar p^*\bigr).
\]
The means contribute the positive semidefinite matrix $\gamma\bar p\bar p^*$.
Thus to bound the smallest eigenvalue of $B_0$ from below, it
suffices to bound the local variances from below uniformly in $v$.

\emph{4. The auxiliary operators.}
Fix $v\in S$ and write $q=q_v$, $K_H=K_{H,v}$. In the model
$L_v=\cO_v x_v\perp M$ choose a hyperbolic pair $e,e'$ in $M$
with $\langle e,e'\rangle=1$ as in \S\ref{ss:cartan}. Such a pair
exists even for the non-split stabilizer when $d=5$. Let $a$
scale $e,e'$ by $\varpi^{-1},\varpi$ respectively and fix their
orthogonal complement. Set
\[
   C_v=K_HaK_H,\qquad
   T_v=\vol(C_v)^{-1/2}\mathbf 1_{C_v}.
\]
The unimodular complement of this plane in $M$ has rank $d-3\geq2$
and contains a vector of unit norm. Reflection in this vector
normalizes $K_H$ and commutes with $a$, so $C_v$ is invariant
under the orthogonal outer action when present. Composing the
reflection with the swap of $e,e'$ gives an element of $K_H$
conjugating $a$ to $a^{-1}$. Thus $T_v$ is standard and self-adjoint.

\emph{5. Uniform variance.}
Write $\bar\nu_v=(s_{H_v})_*\nu_{H_v}$. Since $1\notin C_v$ and
$\lVert T_v\rVert_2=1$, inversion and Plancherel give
\[
   \int P_v\,d\bar\nu_v=0,\qquad \int P_v^2\,d\bar\nu_v=1.
\]
To compare $\mu_v$ with $\bar\nu_v$, put $N_G=2\lfloor d/2\rfloor$
and $\epsilon=1/(N_G^2+1)$. Lemma~\ref{lem:LRS} gives
$|\alpha|\le q^{1/2-\epsilon}$ for every $\alpha\in S(\Pi_v)$.
For tempered spherical $\sigma_v$, all $\beta\in S(\sigma_v)$ have
modulus one, including the forced eigenvalues $1,-1$ in the non-split
case. The tensor product and the two adjoint products in
\eqref{eq:euler-density} therefore satisfy, term by term,
\[
  |q^{-1/2}\alpha\beta|\leq q^{-\epsilon},\qquad
  |q^{-1}\alpha\alpha'|\leq q^{-2\epsilon},\qquad
  |q^{-1}\beta\beta'|=q^{-1}.
\]
The number of factors is bounded in terms of $d$ alone and
$\Delta_G=1+O_d(q^{-2})$. Thus uniformly in both local models
\[
    I_{\Pi_v}(\sigma_v)=1+O_d(q^{-\epsilon}).
\]
For large $X$ it follows that $\mu_v\geq\tfrac12\bar\nu_v$.
The mean of $P_v$ may change under $\mu_v$, so we use, for every
$c\in\R$,
\[
   \int |P_v-c|^2\,d\mu_v
   \geq \tfrac12\int |P_v-c|^2\,d\bar\nu_v
   =\tfrac12(1+c^2).
\]
Taking the infimum over $c$ gives the desired uniform bounds
\[
  \operatorname{Var}_{\mu_v}(P_v)\geq\tfrac12
  \quad(v\in S),\qquad B_0\geq(\gamma/2)I_m.
\]

\emph{6. Volume and level.}
To estimate the error we need two bounds on $C_v$. Both use
the same consequence of orthogonality. For an isometry $k$, write
$ke=ue+z+te'$ with $z\perp e,e'$. Then $Q(ke)=0$ gives
$ut=-Q(z)$. In the block order $e$, complement, $e'$, conjugation $k\mapsto a^{-1}ka$
divides the lower left entry $t$ by $\varpi^2$ and the other two
strictly lower blocks by $\varpi$. No other block loses integrality.

First, suppose $k\in K_H$ stabilizes the line of $e$ modulo
$\varpi$. Then $u$ is a unit and $z$ is divisible by $\varpi$,
so $t\in\varpi^2\cO_v$. For $y$ in the complement in $M$,
\[
   0=\langle ky,ke\rangle\equiv u\langle ky,e\rangle\pmod\varpi.
\]
Thus the $e'$-coordinate of $ky$ is divisible by $\varpi$ as well,
and $a^{-1}ka$ is integral. Hence $K_H\cap aK_Ha^{-1}$ contains
the line stabilizer. By the orbit--stabilizer formula,
\[
   \vol(C_v)=[K_H:K_H\cap aK_Ha^{-1}]
   \leq\#\{\text{isotropic lines in }M/\varpi M\}\ll_d q^{d-3}.
\]
Indeed, diagonalizing the form and fixing all but one coordinate
gives at most $2q^{d-2}$ zeros, and each isotropic line contains $q-1$
nonzero vectors.

Second, let $K_G(n)$ be the subgroup of $K_v$ congruent to the
identity modulo $\varpi^n$, with $K_G(0)=K_v$. We claim that
\begin{equation}\label{eq:one-step-level}
   y^{-1}K_G(n)y\subseteq K_G(n-1)
   \qquad (n\geq1,\ y\in C_v).
\end{equation}
By normality in $K_v$ it suffices to take $y=a$. For $k\in K_G(n)$
we now work in the full lattice $L_v$. Here $u$ is a unit and
$z\in\varpi^n L_v$, so $t\in\varpi^{2n}\cO_v$. The only entry of
$a^{-1}(k-1)a$ that can lose two powers of $\varpi$ thus has
valuation at least $2n-2\geq n-1$.

\emph{7. The error in one entry.}
For $v,w\in S$ the $(v,w)$-entry tests $bP_vP_w$. This is the
transform of $g=h*T_v*T_w$, with each function extended by Hecke
units to $R\cup S$. Thus even as $S$ grows, each entry uses only
two auxiliary operators. Since $\|T_v\|_1=\vol(C_v)^{1/2}$ and
the units have norm one,
\[
  \|g\|_1\leq\|h\|_1\|T_v\|_1\|T_w\|_1\ll_h X^{d-3}.
\]
Finite translations commute with differentiation at infinity,
so \eqref{eq:Phi} gives $\|\Phi_g\|_{C^1}\ll_f\|g\|_1$.

By Lemma~\ref{lem:compact-test} choose a fixed multiple $m_0$
of $\ell(f)$ such that $y^{-1}K(m_0)y\subseteq K(\ell(f))$
for $y\in\supp h$. For large $X$ all auxiliary residue
characteristics are prime to $m_0$. Write $p_v$ for the rational
prime below $v$ and put $M_*=m_0p_vp_w$. If $v\ne w$,
$K(M_*)$ has depth at least one at both places, even if $p_v=p_w$.
If $v=w$, the local support lies in $C_vC_v$ and $K(M_*)$ has
depth at least two. For $y_v=y_1y_2$ with $y_1,y_2\in C_v$,
two applications of \eqref{eq:one-step-level} give
\[
  y_v^{-1}K_G(2)y_v
  \subseteq y_2^{-1}K_G(1)y_2\subseteq K_v.
\]
At each remaining place $v'\in S$ the Hecke unit is supported
in $K_{H,v'}\subseteq K_{v'}$. Since $L_{v'}=L_{0,v'}$, the
local factor of $K(M_*)$ is a principal congruence subgroup of
$K_{v'}$ and hence normal in it. Thus for every $y\in\supp g$,
\[
   y^{-1}K(M_*)y\subseteq K(\ell(f)).
\]
Since also $K(M_*)\subseteq K(\ell(f))$, right translation by
$K(M_*)$ fixes both factors involving $f$ in \eqref{eq:Phi}.
Hence $\ell(\Phi_g)\leq M_*\ll_h X^2$.

Combining the two bounds in Theorem~\ref{thm:spectral} gives
\[
   |(B_x-B_0)_{v,w}|
   \ll D^{-\delta}\ell(\Phi_g)\|\Phi_g\|_{C^1}
   \ll D^{-\delta}X^{d-1}.
\]
This estimate is uniform as $S$ varies. Lemmas~\ref{lem:transport}
and~\ref{lem:ambient} are identities, and the translating element
in Theorem~\ref{thm:equi} always lies in $K_0$.

\emph{8. Counting positive eigenvalues.}
Put $E=B_x-B_0$ and let $z_1,\ldots,z_k$ be an orthonormal basis
of the nonpositive spectral subspace of $B_x$. Since
$B_0\geq(\gamma/2)I_m$, each such direction satisfies
$\|Ez_j\|\geq |z_j^*Ez_j|\geq\gamma/2$. Extending to an
orthonormal basis of $\C^m$ gives
\[
  k(\gamma/2)^2\leq\sum_{j=1}^k\|Ez_j\|^2
  \leq\|E\|_{\mathrm{HS}}^2
  =\sum_{v,w\in S}|E_{v,w}|^2
  \ll m^2D^{-2\delta}X^{2d-2}.
\]
As $m\asymp X/\log X$, the proportion of nonpositive eigenvalues
satisfies
\[
   \frac{k}{m}\ll\frac{X^{2d-1}}{D^{2\delta}\log X}.
\]
We now take $X=D^{2\delta/(2d-1)}$, so that $k/m\ll1/\log X$.
By \eqref{eq:transfer-count},
\[
   N_x\geq\dim E_+(B_x)=m-k\gg\frac{X}{\log X}
      \gg\frac{D^{2\delta/(2d-1)}}{\log D}.\qedhere
\]
\end{proof}

The exponent uses the linear dependence on $\ell(\phi)$ in
Theorem~\ref{thm:equi}, inherited from \cite[Corollary~2.3]{ELMW25}.
With $\ell(\phi)^a$ in place of $\ell(\phi)$ for any fixed $a>0$,
the entry error would be $O(D^{-\delta}X^{d-3+2a})$.
Taking $X=D^{2\delta/(2d-5+4a)}$ would still give
$N_x\gg X/\log X$.

\subsection{Separation at prescribed places}\label{ss:fixed-places}

Keep the data of Theorem~\ref{thm:main}. Put $D=\cpl(Fx)$,
$s_v=\operatorname{rank}_{F_v}H_v$ and $s_*=\min_{v\in R}s_v\geq1$.
Write $[z]$ for the standard parameter with reciprocal pairs
$z_i^{\pm1}$, $1\leq i\leq s_v$, adjoining $1,-1$ in the
non-split case. Permutations and independent inversions of the
coordinates form a group $W_v$ whose orbits are precisely the
standard classes. On the tempered locus use the quotient distance
\[
  d_v([z],[b])=\min_{w\in W_v}\|wz-b\|_\infty.
\]

\begin{corollary}\label{cor:fixed-places}
In Theorem~\ref{thm:main} one may take $D_M=\exp(CM^{1/s_*})$
and require, simultaneously,
\[
  d_v(B_{\sigma_i,v},B_{\sigma_j,v})\geq cM^{-1/s_v}
  \qquad(i\ne j,\ v\in R).
\]
Here $c,C>0$ depend only on the fixed data. For sufficiently
large $D$ the marginal in Remark~\ref{rem:nonconcentration}
satisfies
\[
  \sup_{B\in\sphdual{v}}\nu_{x,v}(\{B\})\ll(\log D)^{-s_v}
  \qquad(v\in R).
\]
For some $\rho>0$ the same bound holds for the mass of every
$d_v$-ball of radius $\rho/\log D$ in $\sphdual{v}^{\mathrm{temp}}$.
\end{corollary}

In particular, on every sufficiently complex admissible line
one can select $\gg(\log D)^{s_*}$ summands satisfying
\ref{main:generic}--\ref{main:L} of Theorem~\ref{thm:main}
with pairwise distinct standard parameters at every $v\in R$.
If we require separation only at a given $v\in R$ while retaining
all the local conditions in \ref{main:local}, we can select
$\gg(\log D)^{s_v}$ such summands.

\begin{proof}
The proof consists of three steps.
In paragraph~1 we construct an invariant Laurent polynomial
concentrated near a prescribed Satake parameter.
In paragraph~2 we bound the cost of the corresponding Hecke
test and deduce a uniform bound on the period weight of
balls of radius comparable to $1/\log D$.
In paragraph~3 we use this bound to select summands
successively, ensuring simultaneous separation at every
prescribed place.

\emph{1. A test at one parameter.}
Fix $v\in R$ and abbreviate $s=s_v$, $W=W_v$, $T=(S^1)^s$.
Given $[b]\in\sphdual{v}$, take $|b_i|\geq1$ by inversion.
For an integer $n\geq1$ put
\[
  L_b(z)=\prod_{i=1}^s\left(\frac1n\sum_{j=0}^{n-1}(z_i/b_i)^j\right),
  \qquad
  P(z)=1-\prod_{w\in W}\bigl(1-L_b(wz)\bigr).
\]
Then $P$ is $W$-invariant and $P(b)=1$ since $L_b(b)=1$.
The sum of the absolute values of the Laurent coefficients of
$L_b$ is at most one, so the corresponding sum for $P$ is
$O_s(1)$. Its Laurent degree is $O_s(n)$, whence $P$ is
$O_s(n)$-Lipschitz on $T$. For tempered $[b]$ it follows that
$|P(z)|\geq1/2$ whenever $z\in T$ and $d_v([z],[b])\leq c_1/n$,
with $c_1>0$ sufficiently small.

On $T$ we have $|L_b|\leq1$, and orthogonality for probability
Haar measure gives
\[
  \int_T |L_b|^2=\prod_{i=1}^s
  \left(n^{-2}\sum_{j=0}^{n-1}|b_i|^{-2j}\right)\leq n^{-s}.
\]
Each term in the expansion of $P$ contains a factor $L_b(wz)$
and the other factors have modulus at most one. Hence
$\int_T|P|^2\ll n^{-s}$. By Proposition~\ref{prop:full-support}
and its proof, $\mu_v$ is the image of a bounded density on $T$.
Thus $\int |P|^2\,d\mu_v\ll n^{-s}$.

\emph{2. Cost of the test.}
We express $P$ as the transform of a linear combination of
convolution products of length $O(n)$ in a fixed finite set of
standard Hecke functions, with absolute coefficient sum $e^{O(n)}$.
Each $z_i^{\pm1}$ is a root of
$\prod_{j=1}^s (Z-z_j)(Z-z_j^{-1})$. The coefficients of this
polynomial are fixed standard transforms by \S\ref{ss:satake},
after removing the forced factor $Z^2-1$ in the non-split case.

Use this monic relation to reduce each exponent to absolute value less than $2s$.
Each step introduces one Hecke factor and gives at most $2s$
terms of smaller remaining degree. Thus each monomial yields
at most $(2s)^{O(n)}$ terms after $O(n)$ steps along each branch.
Averaging over $W$ preserves $P$ and the Hecke factors. The
finitely many residual monomial averages are standard transforms
by Satake, being symmetric polynomials in the $z_i+z_i^{-1}$.

Extend the resulting function $h$ by the Hecke units at the other
places of $R$. Then $g=h^* * h$ has transform $|P|^2$ on the
whole unitary spherical dual, and the convolution inequality gives
$\|g\|_1\leq\|h\|_1^2\leq e^{O(n)}$. In the basis of
\S\ref{ss:equi-statement} choose a common denominator $A$ for
the supports of the fixed generators and their inverses.
Each $y\in\supp(g)$ is a product of at most $k=O(n)$ such
elements, so $A^k$ clears the denominators of $y$ and $y^{-1}$.
Put $m_0=\ell(f)$. For $u\in K(A^{2k}m_0)$, writing
$u-1=A^{2k}m_0 Z$ with $Z$ integral gives
$y^{-1}uy-1=m_0(A^ky^{-1})Z(A^ky)$.
Hence, as in Lemma~\ref{lem:compact-test},
\[
  y^{-1}K(A^{2k}m_0)y\subseteq K(m_0).
\]
Thus $K(A^{2k}m_0)$ fixes both factors involving $f$ in
\eqref{eq:Phi}, giving $\ell(\Phi_g)\leq A^{2k}m_0\leq e^{O(n)}$.
Also $\|\Phi_g\|_{C^1}\ll_f\|g\|_1$ by \eqref{eq:Phi}.

Since $\|r_xf\|^2\to\|f\|^2>0$, Theorem~\ref{thm:spectral} gives
\[
  \int |P|^2\,d\nu_{x,v}
    \ll n^{-s}+D^{-\delta}e^{O(n)}\ll n^{-s}
  \qquad(1\leq n\leq c_0\log D)
\]
uniformly in $[b]$. Indeed, if the exponential factor is at most
$e^{an}$, taking $0<c_0<\delta/(2a)$ makes the error
$O(D^{-\delta/2})$ throughout this range. Thus every ball
of radius $c_1/n$ in the tempered locus has $\nu_{x,v}$-mass
$O(n^{-s})$. Since $P(b)=1$ even for non-tempered $[b]$, taking
$n=\lfloor c_0\log D\rfloor$ gives the bound on all atoms.

\emph{3. Simultaneous selection.}
As in Theorem~\ref{thm:selection}, the open set
$U=\prod_{v\in R}(\Omega_v\cap\sphdual{v}^{\mathrm{temp},*})$
has positive limiting mass. By Portmanteau its normalized period
weight is at least some $\eta>0$ for large $D$. To make $M$
selections it suffices to discard less than $\eta/M$ of the
total weight at each step. We therefore take
$n_v=\lceil K M^{1/s_v}\rceil$ with $K\geq1$ fixed and large.
Since $n_v\leq(K+1)M^{1/s_*}$, the condition
$D\geq\exp(CM^{1/s_*})$ ensures $n_v\leq c_0\log D$ at every
place for sufficiently large $C$. Since $M\geq1$, we may also
choose $C$ so that $e^C$ exceeds all fixed thresholds for $D$
above, including the one for the lower bound $\eta$.

Each time we select a positive-weight class in $U$, discard all
classes in $U$ within $c_1/n_v$ of its parameter at \emph{any}
$v\in R$. By the marginal bounds the discarded weight is at most
\[
  C'\sum_{v\in R}n_v^{-s_v}\leq\frac{C'|R|}{KM}<\frac{\eta}{M}
\]
for large enough $K$. After fewer than $M$ choices, positive
weight remains in $U$. Since $c_1/n_v\geq c_1M^{-1/s_v}/(K+1)$,
the $M$ choices have the required separation with $c=c_1/(K+1)$.
Discarding classes only at $v$ gives the single-place assertion
for $D\geq\exp(CM^{1/s_v})$.
The proof of Theorem~\ref{thm:selection} and \S\ref{ss:JZ} give
the asserted realizations, periods and central values.
\end{proof}

\raggedbottom
\bibliographystyle{amsalpha}
\bibliography{refs}

\end{document}